\documentclass[11pt]{article}
\usepackage[letterpaper, left=1in, top=1in, right=1in, bottom=1in, verbose, ignoremp]{geometry}

\usepackage{url}
\usepackage[colorlinks,citecolor=blue, linkcolor=blue,urlcolor = blue]{hyperref}
\usepackage{latexsym,amssymb,amsmath,amsfonts,color,fancyvrb,amsthm,enumerate,subcaption,mathrsfs}
\usepackage[authoryear,round]{natbib}
\usepackage[dvipsnames]{xcolor}
\usepackage{xy}\xyoption{all} \xyoption{poly} \xyoption{knot}
\usepackage{float}
\usepackage{bm}
\usepackage{bbm}
\usepackage{multicol,multirow}
\usepackage{array}
\usepackage{relsize}
\usepackage{chngcntr}
\usepackage{etoolbox}
\usepackage{caption}
\usepackage{makecell}
\usepackage{tikz}
\usepackage{placeins}
\usepackage{mdframed}
\usetikzlibrary{decorations.pathreplacing,calc}
\usetikzlibrary{shapes,backgrounds}
\usetikzlibrary{patterns}
\usetikzlibrary{cd}
\usepackage{amsopn}
\usepackage{calc}
\usepackage{algorithm}
\usepackage{afterpage}
\usepackage[noend]{algpseudocode}
\usepackage{hyperref}
\usepackage{mathtools}

\usepackage{tikz-cd} 
\usepackage{booktabs}
\usepackage{amscd} 
\usepackage{comment}
\usepackage{enumitem}

\usepackage{graphicx} 
\usetikzlibrary{decorations.pathreplacing,backgrounds}
\usepackage{wrapfig}
\usepackage{pgf}
\usepackage{pgfplots}
\usetikzlibrary{pgfplots.external}
\usetikzlibrary{arrows}
\usetikzlibrary{arrows.meta}
\usepackage{nicematrix}
\pgfplotsset{compat=1.18}

\usepackage[title]{appendix}

\usetikzlibrary{calc, fit, shapes, positioning, backgrounds}

\usepackage[capitalize,nameinlink,compress]{cleveref}
\crefname{figure}{Figure}{Figures}
\crefname{equation}{}{} 
\crefname{assumption}{Assumption}{Assumptions}
\crefname{subsection}{Subsection}{Subsections}
\crefname{prop}{Proposition}{Propositions} 
\crefname{cor}{Corollary}{Corollaries} 

\newcounter{cdrow}

\newtheorem{theorem}{Theorem}[subsection]
\newtheorem*{theorem*}{Theorem}
\newtheorem{cor}[theorem]{Corollary}
\newtheorem{lemma}[theorem]{Lemma}
\newtheorem{prop}[theorem]{Proposition}

\newtheorem*{claim*}{Claim}
\newtheorem*{claimproof*}{Proof of claim}

\newtheorem{definition}[theorem]{Definition}

\theoremstyle{remark}
\newtheorem{remark}[theorem]{Remark}

\theoremstyle{definition}
\newtheorem{example}[theorem]{Example}
\newtheorem*{example*}{Example}

\def\log{{\rm log}}

\makeatletter
\newcommand*{\op}{%
  \DOTSB
  \mathop{\vphantom{\bigoplus}\mathpalette\matt@op\relax}%
  \slimits@
}
\newcommand\matt@op[2]{%
  \vcenter{\m@th\hbox{\resizebox{\widthof{$#1\bigoplus$}}{!}{$\boxplus$}}}%
}
\makeatother

\DeclareMathOperator{\im}{im}
\DeclareMathOperator{\corank}{corank}

\definecolor{skyblue}{RGB}{0, 180, 250}

\makeatletter
\def\@biblabel#1{}
\makeatother

\makeatletter
\patchcmd{\NAT@citex}
  {\@citea\NAT@hyper@{%
     \NAT@nmfmt{\NAT@nm}%
     \hyper@natlinkbreak{\NAT@aysep\NAT@spacechar}{\@citeb\@extra@b@citeb}%
     \NAT@date}}
  {\@citea\NAT@nmfmt{\NAT@nm}%
   \NAT@aysep\NAT@spacechar\NAT@hyper@{\NAT@date}}{}{}

\patchcmd{\NAT@citex}
  {\@citea\NAT@hyper@{%
     \NAT@nmfmt{\NAT@nm}%
     \hyper@natlinkbreak{\NAT@spacechar\NAT@@open\if*#1*\else#1\NAT@spacechar\fi}%
       {\@citeb\@extra@b@citeb}%
     \NAT@date}}
  {\@citea\NAT@nmfmt{\NAT@nm}%
   \NAT@spacechar\NAT@@open\if*#1*\else#1\NAT@spacechar\fi\NAT@hyper@{\NAT@date}}
  {}{}

\makeatother

\begin{document}

\def\spacingset#1{\renewcommand{\baselinestretch}%
{#1}\small\normalsize} \spacingset{1}

\begin{flushleft}
{\Large{\textbf{Notions of Rank for Persistent Homotopy}}}
\newline
\\
Neha Kanaginhal$^{1,*}$, Yulin Song$^{2,*}$, Isaac Ren$^{2,\dagger}$, Kamillo Ferry$^{2}$, and Anthea Monod$^{2}$
\\
 \bigskip
 \bf{1} Department of Mathematics, University of Oxford, UK
 \\
 \bf{2} Department of Mathematics, Imperial College London, UK
 \\
 {\normalfont\small
$^{*}$ Equal contribution.
}
\\
 \bigskip
 $\dagger$ Corresponding e-mail: i.ren@imperial.ac.uk
\end{flushleft}


\section*{Abstract}
The rank invariant is a fundamental tool in persistent
homology, which provides a numerical summary of the evolution of topological features over a filtration. Extending this notion to persistent homotopy presents theoretical and computational challenges due to the nonabelian structure of fundamental groups. We introduce two complementary notions of rank for persistent fundamental groups based on finite and free group quotients: the \(Q\)-rank and the corank. The \(Q\)-rank is parameterized by a finite group \(Q\) and extracts information from homomorphisms into \(Q\); it generalizes the classical homological rank invariant over prime fields. We give its structural properties and show that it admits a weighted barcode representation satisfying stability guarantees analogous to those of classical persistent homology. We also adapt the notion of corank from geometric group theory to the persistence setting, which captures complementary information through free quotients, but exhibits fundamentally different structural properties. We develop algorithms for computing both invariants, analyze their computational complexity, and study their distinguishing power through theoretical examples and computational experiments. Our work provides mathematical and computational foundations for rank-based approaches to nonabelian persistence.

\paragraph{Keywords:} Topological data analysis, rank invariant, persistent homotopy, corank


\section{Introduction}
\label{sec:intro}
\begin{figure}
\centering
\begin{tikzpicture}[
  x=1.25cm, y=1.25cm,
  line cap=round, line join=round, font=\small
]
  \definecolor{wedgeBlue}{RGB}{38,91,125}
  \definecolor{wedgeGlobe}{RGB}{82,139,166}

  \shade[
    shading=radial,
    inner color=white,
    outer color=wedgeGlobe!35
  ] (1.15,0) circle[radius=1.15];

  \draw[wedgeBlue, line width=0.8pt]
    (1.15,0) circle[radius=1.15];

  \draw[wedgeBlue!45, densely dashed, line width=0.45pt]
    (0,0) arc[
      start angle=180, end angle=0,
      x radius=1.15, y radius=0.31
    ];
  \draw[wedgeBlue!65, line width=0.55pt]
    (0,0) arc[
      start angle=180, end angle=360,
      x radius=1.15, y radius=0.31
    ];

  \draw[wedgeBlue!45, line width=0.45pt]
    (1.15,1.15)
      .. controls (0.52,0.57) and (0.52,-0.57)
      .. (1.15,-1.15)
    (1.15,1.15)
      .. controls (1.78,0.57) and (1.78,-0.57)
      .. (1.15,-1.15);

  \draw[wedgeBlue, line width=1.15pt]
    (0,0)
      .. controls (-0.35,0.80) and (-1.40,1.70)
      .. (-2.25,1.22)
      .. controls (-3.10,0.72) and (-2.32,0.07)
      .. (-1.53,0.13)
      .. controls (-0.90,0.18) and (-0.38,0.45)
      .. (0,0);

  \draw[wedgeBlue, line width=1.15pt]
    (0,0)
      .. controls (-0.35,-0.80) and (-1.40,-1.70)
      .. (-2.25,-1.22)
      .. controls (-3.10,-0.72) and (-2.32,-0.07)
      .. (-1.53,-0.13)
      .. controls (-0.90,-0.18) and (-0.38,-0.45)
      .. (0,0);

  \node[text=wedgeBlue] at (-1.53,0.72) {$S^1$};
  \node[text=wedgeBlue] at (-1.53,-0.72) {$S^1$};
  \node[text=wedgeBlue] at (1.32,-0.56) {$S^2$};

  \filldraw[fill=black, draw=white, line width=0.5pt]
    (0,0) circle[radius=2pt];
  \node[anchor=east, inner sep=0pt] at (-0.16,0) {$x_0$};
\end{tikzpicture}
\caption{The wedge sum \(S^1\vee S^2\vee S^1\),
with common basepoint \(x_0\).}
\label{fig:mickey_mouse}
\end{figure}
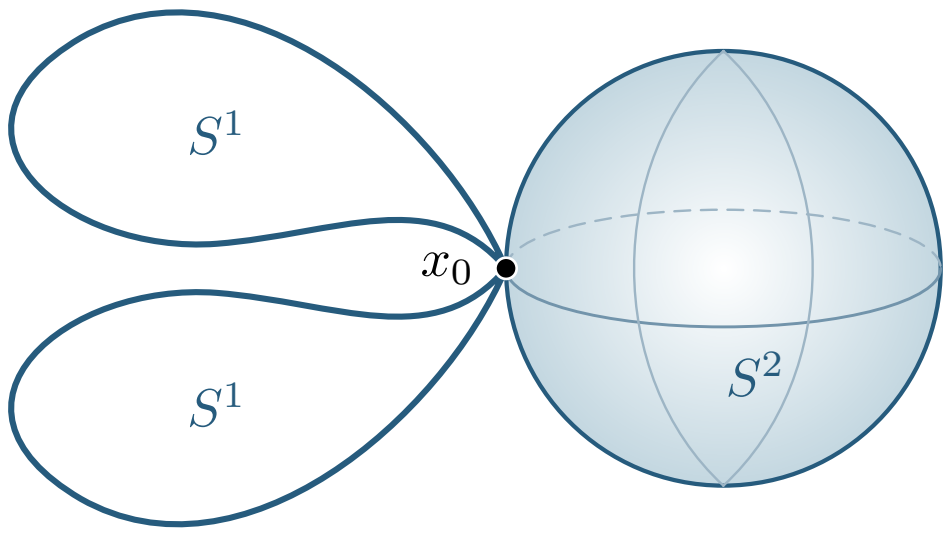

Persistent homology is a central methodology in computational topology for studying the evolution of topological feature over multiple scales.  In degree 1, it describes the birth and death of loops, but information on how these loops interact remains limited. The first integral homology group is the abelianization of the fundamental group, which discards information on the noncommutativity of loops. A classical example of this loss of information is seen in the torus and the wedge of two circles and a sphere (see \Cref{fig:mickey_mouse}), which have isomorphic integral homology groups in all
degrees but distinct fundamental groups. On the torus, the two generating loops commute, but on the wedge they do not. Distinctions such as these can be captured by persistent homotopy
(e.g., \cite{fernandez2026persistence}).

Extending persistent homology to persistent homotopy introduces theoretical and computational challenges. Unlike persistent homology over a field, persistent
fundamental groups take values in a category that is nonlinear and nonabelian, so many classical tools do not readily generalize. In particular, the rank invariant, which quantifies persistence through the dimension of the image of a linear map, has no immediate analogue that at the same time retains nonabelian information and is computationally tractable.

The focus of this paper is therefore how to define a notion of rank and compute it in the context of persistent homotopy. We introduce two complementary notions of rank for persistent homotopy based on finite and free group quotients: the $Q$-rank and the corank. We establish their structural properties and show that the \(Q\)-rank generalizes the classical rank invariant over prime fields and admits a stable
weighted barcode representation. We develop algorithms for computing these invariants, analyze their computational complexity, and investigate their distinguishing power through theoretical examples and experiments.

\section{Background}
\label{sec:background}
We recall the classical rank invariant for persistent
homology and its main properties, followed by the
functorial formulation of persistent fundamental
groups and their computational representation. We also provide background on group-theoretic notions of rank, finite and free quotients, and distances between persistence functors and their invariants.

\subsection{Rank Invariants for Persistent Homology} 

Let \(\mathbb{F}\) be a field and let \((P, \leq)\) be a poset. A \emph{persistence module} is a functor
\(M: P \to \mathbf{Vec}_{\mathbb{F}}\), where \(\mathbf{Vec}_{\mathbb{F}}\) denotes the category of vector spaces over $\mathbb{F}$. Applying the homology
functor \(H_k(\bullet; \mathbb{F})\) to a filtration \(X\) gives the \emph{persistent homology module} \(H_k(X_\bullet; \mathbb{F})\), with structure maps induced by the filtration inclusions. Throughout this paper, we consider pointwise finite-dimensional persistence modules.

A natural way to summarize the structure of a persistence module is to take the ranks of its structure maps. This construction was first developed under the framework of \emph{size theory} \citep{frosini1992measuring, frosini2001size} and appears in persistent homology as \emph{persistent Betti numbers}
\citep{edelsbrunner2002topological}.

\begin{definition}[Rank invariant]
\label{def:rank-invariant}
Let \(M: P \to \mathbf{Vec}_{\mathbb{F}}\) be a
pointwise finite-dimensional persistence module. Its \emph{rank invariant} is the function \(\rho_M: \operatorname{Int}(P) \to \mathbb{Z}_{\geq 0},\) where \(\operatorname{Int}(P):= \{(i,j) \in P\times P: i \leq j\}\), defined by \(\rho_M(i,j) := \dim_{\mathbb{F}} \operatorname{im}(M(i\leq j)).\)
\end{definition}

In the case of persistent homology, \(\rho_M(i,j)\) counts the number of independent homology classes present at parameter (time) \(i\) that remain nontrivial at parameter \(j\). We write
\[
    \beta_k^{i,j} := \dim_{\mathbb{F}} \operatorname{im} \bigl(H_k(X_i;\mathbb{F}) \to H_k(X_j;\mathbb{F})\bigr)
\]
for the corresponding persistent Betti numbers.

In single-parameter persistence, the rank invariant is equivalent to the usual barcode and persistence diagram representations and is therefore a complete invariant of pointwise finite-dimensional persistence modules indexed by \(\mathbb{R}\) \citep{zomorodian_computing_2005, crawley-boevey_decomposition_2015}. In particular, for a module admitting a barcode \(\mathcal{B}(M)\), we have
\(\rho_M(i,j) =\# \{I\in\mathcal{B}(M): i,j\in I\},\) where intervals are counted with multiplicity.

The rank invariant satisfies two fundamental
structural properties. For
\(i_1\leq i_2\leq j_1\leq j_2\), we have
\[
    \rho_M(i_1,j_2)
    \leq \rho_M(i_2,j_1), \quad \text{ and } \quad
    \rho_M(i_1,j_1)+\rho_M(i_2,j_2)
    \leq \rho_M(i_1,j_2)+\rho_M(i_2,j_1).
\]
The first is the monotonicity property; the
second is the four-point inequality underlying
the nonnegativity of barcode multiplicities.

Importantly, the definition of the rank invariant does not rely on an interval decomposition nor a total ordering of the parameter space. This property makes it especially amenable to the extension of \emph{multiparameter persistence}, where it remains a useful though incomplete invariant \citep{carlsson2009theory}. Beyond its theoretical significance, the rank invariant has also been studied as a functional representation of persistent
homology, with stability guarantees and applications to statistical inference and machine learning in both single- and multiparameter settings \citep{wang2024stability}. The usefulness of the rank invariant motivates our search for analogous numerical summaries for persistence modules that take values in categories rather than vector spaces.

In this work, we focus on the \emph{persistent fundamental groups}, where the nonabelian structure of the underlying groups poses an additional challenge in defining and computing analogous and appropriate notions of rank.

\subsection{Persistent Fundamental Groups}
\label{sec:persistent-fundamental-groups}

The study of persistence over homotopy groups was first studied by \cite{frosini1999size_homotopy}, who introduced \emph{size homotopy groups} in the context of size theory to obtain lower bounds for natural size distances. Their construction considers the images of homomorphisms between homotopy groups induced by inclusions of sublevel sets. More recently, \cite{memoli2025persistent} developed a functorial framework for persistent homotopy groups of metric spaces and studied their structure and stability properties. In our work, we adopt a functorial formulation of persistent fundamental groups over arbitrary indexing posets.

Let \(P,\leq\) be a partially ordered set (poset), which we view as a category with a unique morphism \(i\to j\) whenever \(i\leq j\). A filtration of pointed topological spaces indexed by \(P\) is a functor \(X \colon P \to \mathbf{Top}_*\) with structure maps that are inclusions. Denote the space at parameter \(i\) by \(X_i\) and assume a common basepoint \(x_0\) throughout the filtration.

\begin{definition}
The \emph{persistent fundamental group} of a filtration \(X \colon P \to \mathbf{Top}_*\) is the functor
\(
G = \pi_1 \circ X \colon P \to \mathbf{Grp}
\)
given by 
\[
G_i = \pi_1(X_i, x_0), \qquad \varphi_{i.j} = X(i \leq j)_*
\]
where \(X(i \leq j) \colon X_i \hookrightarrow X_j\) is the filtration inclusion for \(i \leq j\). The structure maps satisfy
\[
\varphi_{i,i} = \operatorname{id}_{G_i} \qquad \varphi_{j,k} \circ \varphi_{i,j} = \varphi_{i,k}
\]
for all \(i \leq j \leq k\).
\end{definition}

As an invariant, the persistent fundamental group records the fundamental groups at individual scales as well as how loop classes are identified or become trivial as the filtration grows \citep{memoli2025persistent}. At disconnected stages, \(G_i\) describes only the component containing \(x_0\); we will use this convention throughout.

For path connected spaces, the first integral homology is naturally the abelianization of its fundamental group:
\(
H_1(X_i;\mathbb Z)\cong G_i/[G_i,G_i].
\)
These isomorphisms commute with the inclusion-induced maps \citep{Hatcher}.  As a result, first persistent homology \(H_1\) with integer coefficients is obtained by composing the persistent fundamental group with the abelianization functor. Our goal is to study alternative constructions that give rise to numerical summaries of the persistent fundamental group while retaining information beyond its abelianization.

\subparagraph{Computational Representation: Finite Presentations and Structure Maps.} For computational purposes, we require explicit finite presentations of the fundamental groups at each filtration stage, together with a representation of the induced homomorphisms between them. Algorithms for computing both fundamental group
presentations and induced homomorphisms from finite regular CW complexes have been developed by~\cite{Brendel} using discrete vector fields. We recall briefly the standard construction of fundamental group presentations for simplicial complexes and discuss how the filtration-induced homomorphisms can be represented by these presentations.

We consider filtrations of
finite simplicial complexes. At each parameter value \(i\), we obtain a finite presentation of \(G_i\) using the
standard edge--triangle construction
\citep{Brendel,memoli2025persistent}. Choose a spanning tree \(T_i\) of the 1-skeleton of the basepoint component. Each oriented non-tree edge \(e=(u,v)\) determines a generator represented by the
based loop
\(
\ell_e^i=p_u^i\cdot e\cdot(p_v^i)^{-1},
\)
where \(p_v^i\) denotes the unique path in \(T_i\) from \(x_0\) to \(v\). Each 2-simplex contributes a relator given by its oriented boundary word, with tree edges interpreted as the identity. This construction is enough to recover \(G_i\), since the inclusion of the 2-skeleton induces an isomorphism on fundamental groups.

To compute the structure map \(\varphi_{i,j}\), we represent each source generator represented by the complete based loop \(\ell_e^i\) as a word in the generators of the target presentation. In general, rewriting only the non-tree edge \(e\) is not enough, because edges that belong to \(T_i\) need not belong to \(T_j\). Thus, simplifications of presentation must preserve the change-of-generator information necessary in order to transport the structure maps.

\subsection{Group-Theoretic Notions of Rank}
\label{sec:group_rank}

Unlike vector-space dimension, notions of rank in group theory capture different aspects of group structure and have different algebraic and computational properties. We review the classical notion of generating rank and its limitations, then move on to alternative approaches based on free and finite quotients.

\subparagraph{Generating Group Rank.}
Let \(G\) be a finitely generated group. 
\begin{definition}
    The \emph{generating rank} of \(G\) is the minimum cardinality of a generating set, 
    \[
        d(G) \coloneq \min\{\lvert S\rvert : S\subseteq G, \langle S\rangle=G\}.
    \]
\end{definition}

Unlike vector-space dimension, the generating rank is not monotone under taking subobjects. For example, a vector subspace cannot have a larger dimension than its ambient space, but the free group \(F_2\) admits a subgroup of index 2 that is isomorphic to \(F_3\) \citep[e.g.,][Nielsen--Schreier Theorem, pp.~103–104]{stillwell2012classical}: \(H=\langle a^2,b^2,ab\rangle\). However, the generating rank is monotone under taking quotients: \(d(G/N) \leq d(G)\) for every normal subgroup \(N \lhd G\). Thus, defining the rank of a group homomorphism as the generating rank of its image does not in general preserve the monotonicity property of the classical rank invariant.

An additional challenge is that generating rank is not computable for arbitrary finitely presented groups:
an algorithm computing \(d(G)\) would decide whether \(G\) is trivial by testing whether \(d(G)=0\), and this triviality problem is undecidable \cite[Theorem~2.2]{Rabin1958}. These structural and computational limitations motivate alternative notions of rank based on group quotients.

\subparagraph{Free Quotients.} Let \(F_k\) denote the free group on \(k\) generators, with \(F_0 = 1\) and \(F_1 \cong \mathbb{Z}\). By the universal property of free groups \cite[Section~1.A]{Hatcher}, generating rank admits
the equivalent characterization
\[
    d(G) = \min\{k\geq 0: F_k \twoheadrightarrow G\}.
\]
Reversing the direction of the surjection gives rise to the notion of \emph{corank}, which was originally introduced by \cite{lyndon1959equation} under the term \emph{inner rank}. It was studied in the context of geometric group theory by Jaco \citep{jaco1969heegaard,jaco1972geometric}. The terminology corank was subsequently introduced by \cite{Stallings1995}; see \cite{Gelbukh2015} for further background.

\begin{definition}
\label{def:corank}
The \emph{corank}, or \emph{inner rank}, of a finitely generated group \(G\) is the largest rank of a free quotient:
\[
    \operatorname{corank}(G)=\max\{k\geq0 : G\twoheadrightarrow F_k\}.
\]
\end{definition}
The maximum exists because the trivial quotient is always available and every free quotient has rank at most \(d(G)\). Moreover, generating rank and corank are related to the rank of the abelianization \citep{Gelbukh2015}: 
\[
    \operatorname{corank}(G)
    \leq \dim_{\mathbb{Q}} H_1(G;\mathbb{Q})
    \leq d(G).
\]
A surjection \(G\twoheadrightarrow F_k\) induces a surjection on first rational homology, while the images of any generating set of \(G\) gives a spanning set of \(H_1(G;\mathbb{Q})\). In particular, for \(G = \pi_1(X)\) where \(X\) is path-connected, the middle term coincides with the first Betti number
of \(X\), which relates these group-theoretic notions of rank to the diagonal values of the classical rank invariant
in degree 1 over \(\mathbb{Q}\).

\begin{example}
\label{ex:corank-abelian}
For \(n\geq1\), we have \(d(F_n)=\operatorname{corank}(F_n)=n\), whereas \(d(\mathbb Z^n)=n\) and \(\operatorname{corank}(\mathbb Z^n)=1\) since a free quotient of an abelian group must be cyclic or trivial. In particular, at \(n=2\), the fundamental groups of the wedge of two circles and the torus have identical generating ranks and abelianizations \(\mathbb Z^2\), but different coranks. 

For a finite cyclic group \(C_n\), \(n\geq2\), we instead have \(d(C_n)=1\) and \(\operatorname{corank}(C_n)=0\), since every nontrivial free group is infinite \citep{Gelbukh2015}.
\end{example}

The cyclic example also illustrates the limitation of free quotients, in the sense that they cannot detect nontrivial finite groups: although \(C_n\) has no nontrivial free quotient, its identity map retains the whole group. This therefore motivates an alternative approach based on finite quotients.

\subparagraph{Finite Quotients.} Fix a finite group \(Q\) and consider the set of
homomorphisms \(\operatorname{Hom}(G,Q)\). Since a homomorphism is determined by its values on its generating set,
\[
    \lvert\operatorname{Hom}(G,Q)\rvert\leq\lvert Q\rvert^{d(G)}<\infty.
\]
Given a finite presentation of \(G\) with \(m\) generators, the set \(\operatorname{Hom}(G,Q)\) can be determined by checking all \(\lvert Q\rvert^m\) possible assignments of generator images in \(Q\) and keeping those satisfying all relators \cite[Proposition~5.2]{FriedlLoh2021}. Note that this computation does not require finding the minimal generating set \(d(G)\). 

Each individual \(f\in\operatorname{Hom}(G,Q)\) determines a finite quotient by the first isomorphism theorem, \(G/\ker f\cong\operatorname{im}f\leq Q. \)
The information captured by these quotients depends on the choice of target group \(Q\).
 
\begin{example}
For the abelian target \(Q=C_2\), every assignment of two generator images defines a map from either \(F_2\) or \(\mathbb Z^2\), giving four homomorphisms in each case. On the other hand, for the symmetric group on three letters \(Q=S_3\), sending the free generators to \((1 \, 2)\) and \((2 \, 3)\) gives a surjection \(F_2\twoheadrightarrow S_3\). No such surjection exists from \(\mathbb Z^2\), since every quotient of an abelian group is abelian. Thus, a nonabelian finite quotient can distinguish these groups despite their identical abelianizations.
\end{example}

In Section~\ref{sec:theory}, we use the information contained in \(\operatorname{Hom}(G,Q)\) to construct a functorial finite quotient of \(G\). This construction provides the basis for a notion of rank for persistent fundamental groups with algebraic sensitivity controlled by the choice of \(Q\).

\subsection{Distances in Persistence Theory}
\label{subsec:distances}

In this subsection, the indexing poset is $\mathbb R$. We call a filtration \emph{constructible} if there are
finitely many values $b_1<\cdots<b_m$ such that its structure maps are
isomorphisms whenever both parameters lie in the same interval of
\[
(-\infty,b_1),\quad [b_1,b_2),\quad\ldots,\quad[b_m,\infty).
\]
This fixes the right-continuous convention at critical values.

\begin{definition}[Interleaving distance]
Let $\mathcal{C}$ be a category, $F,H\colon\mathbb R\to\mathcal C$ functors, and $\varepsilon\geq0$.
An $\varepsilon$-interleaving consists of morphisms
$\alpha_i\colon F_i\to H_{i+\varepsilon}$ and
$\beta_i\colon H_i\to F_{i+\varepsilon}$, natural in $i$, satisfying
\[
\beta_{i+\varepsilon}\circ\alpha_i=F(i\leq i+2\varepsilon),
\qquad
\alpha_{i+\varepsilon}\circ\beta_i=H(i\leq i+2\varepsilon).
\]
The \emph{interleaving distance} of $F$ and $H$ is
\[
d_I(F,H)\coloneq
\inf\{\varepsilon\geq0:
F\text{ and }H\text{ are }\varepsilon\text{-interleaved}\}.
\]
\end{definition}

\begin{definition}[Erosion distance, {\cite{patel2018generalized,puuska2020erosion}}]
Let $f,g\colon\operatorname{Int}(\mathbb R)\to\mathbb R_{\geq0}$ satisfy
$f(i,j)\leq f(i',j')$ whenever $i\leq i'\leq j'\leq j$, and likewise for $g$.
Their \emph{erosion distance} is
\[
d_E(f,g)\coloneq
\inf\left\{\varepsilon\geq0:
\begin{array}{l}
f(i-\varepsilon,j+\varepsilon)\leq g(i,j),\\
g(i-\varepsilon,j+\varepsilon)\leq f(i,j)
\end{array}
\ \text{for all }i\leq j\right\}.
\]
\end{definition}

We use $\inf\emptyset =\infty$ in these distance definitions.

\begin{definition}[Pointed Gromov--Hausdorff distance]
Let $(A,a_0)$ and $(B,b_0)$ be finite pointed metric spaces.
A \emph{correspondence} $C\subseteq A\times B$ is a relation whose two
coordinate projections are surjective. Its distortion is
\[
\operatorname{dis}(C)\coloneq
\sup_{(a,b),(a',b')\in C}|d_A(a,a')-d_B(b,b')|.
\]
For \( (a_0,b_0)\in C\), the \emph{pointed Gromov--Hausdorff distance} is
\[
d_{GH}^{\mathrm{pt}}\bigl((A,a_0),(B,b_0)\bigr)
\coloneq\frac12
\inf_{C\subseteq A\times B}
\operatorname{dis}(C).
\]
\end{definition}

Write $\mathrm{VR}(A,a_0)$ for the pointed filtration obtained by
geometrically realising the Vietoris--Rips complexes: a simplex
$\sigma\subseteq A$ is present at parameter $i\geq0$ when
$\operatorname{diam}(\sigma)\leq i$, and the basepoint is $a_0$.
At $i<0$, take the singleton $\{a_0\}$. We use the following known results.

\begin{lemma}[{\cite{memoli2025persistent}}]
\label{lem:rips-pi1-stability}
Let $(A,a_0)$ and $(B,b_0)$ be finite pointed metric spaces, and set
$X=\mathrm{VR}(A,a_0)$ and $Y=\mathrm{VR}(B,b_0)$. Then
\[
d_I(\pi_1\circ X,\pi_1\circ Y)
\leq2d_{GH}^{\mathrm{pt}}\bigl((A,a_0),(B,b_0)\bigr).
\]
\end{lemma}

\section{Quotient-Based Rank Invariants for Persistent Homotopy}
\label{sec:theory}
Given the structural and computational limitations of generating rank, we study two complementary notions of rank for persistent fundamental groups based on group quotients. We propose the \emph{\(Q\)-rank invariant}, which captures information that is available to us through homomorphisms to a fixed finite group \(Q\). We then adapt the classical corank to the persistence setting, which measures the extent to which free quotients persist across filtration values. We study their structural properties, their relationship to the classical rank invariant in persistent homology, and their computational feasibility.

\subsection{\texorpdfstring{\(Q\)}{Q}-rank}

\subparagraph{The \(Q\)-Reduction Functor.} Our first proposed invariant uses homomorphisms to a fixed finite group \(Q\) to explore the structure of a group \(G\). Instead of choosing a specific homomorphism or quotient, we combine the information captured by all homomorphisms from \(G\) to \(Q\) into a single quotient.

\begin{definition}
\label{def:Q-reduction}
Let \(Q\) be a group. The \emph{Jacobson \(Q\)-radical} \(J_Q(G)\) of a group \(G\) is defined as the normal subgroup \(J_Q(G) = \bigcap_{f\in\operatorname{Hom}(G,Q)} \ker f\). We then define \emph{\(Q\)-reduction} of \(G\) to be the quotient group \[
    R_Q(G) \coloneq G/J_Q(G).
\]
\end{definition}

Intuitively, two elements of \(G\) are identified in \(R_Q(G)\) exactly when they cannot be distinguished by any homomorphism from \(G\) to \(Q\). So \(R_Q(G)\) retains exactly the information about \(G\) that is detectable through homomorphisms to the chosen target group.

\begin{example}
Take \(G = \mathbb{Z}\) and \(Q = C_n\) for \(n\in\mathbb{Z}\).
    A homomorphism \(f\colon G\to Q\) is determined by \(1\mapsto a\) for \(a\in Q\). 
    For \(a=1\), the kernel of \(f\) is \(n\mathbb{Z}\). 
    For every other \(a\in Q\), the kernel is \(m\mathbb{Z}\) for \(m\mid n\). 
    Since \(m\mathbb{Z}\supset n\mathbb{Z}\), we get \(J_Q(G) = n\mathbb{Z}\).
\end{example}

The following result gives two properties that are central to our construction: that the \(Q\)-reduction is finite and that homomorphisms between groups induces homomorphisms between their \(Q\)-reductions.

\begin{prop}
\label{prop:q-functor}
    When $G,H$ are finitely-generated groups and $Q$ is a finite group, 
    \begin{enumerate}
        \item $R_Q(G)$ is a finite group,
        \item For any homomorphism $f\colon G\to H$, $f(J_Q(G))\subseteq J_Q(H)$. 
    \end{enumerate}
    Thus, $R_Q$ is a functor from the category of finitely generated groups to the category of finite groups. 

\begin{proof}
    \begin{enumerate}
        \item Suppose $G$ is generated by $g_1, \ldots, g_n$. Any homomorphism $\phi\colon G\to Q$ is completely determined by the image of these generators $\phi(g_1),\ldots,\phi(g_n)$. So 
        \(
            |\operatorname{Hom}(G,Q)|\leq|Q|^{n}.
        \)
        Suppose $\operatorname{Hom}(G,Q)=\left\{\phi_1,\ldots,\phi_m\right\}$ and define $\Phi \colon G \to Q^m$ as 
        \begin{equation*}
            \Phi(g)=(\phi_1(g), \ldots, \phi_m(g)). 
        \end{equation*}
        Then $\ker(\Phi) = \bigcap_{\phi\in\operatorname{Hom}(G,Q)}\ker\phi=J_Q(G)$ and by the first isomorphism theorem, 
        \begin{equation*}
            R_Q(G)\cong \text{Im}(\Phi) \subseteq Q^m,
        \end{equation*}
        and so $R_Q(G)$ is finite.
        
        \item Let $g\in J_Q(G)$ and $\psi\in\operatorname{Hom}(H,Q)$. The composition $\psi\circ f$ is a homomorphism from $G$ to $Q$, hence $\psi(f(g))$ is trivial, and so $f(g) \in J_Q(H)$.
    \end{enumerate}
    \noindent This means that for every homomorphism $f\colon G\to H$, there is a well defined homomorphism $R_Q(f)\colon R_Q(G)\to R_Q(H)$. The assignment $R_Q$ preserves identities and compositions of homomorphisms, and hence is a functor. 
\end{proof}
\end{prop}

\subparagraph{Relationship to Homology.} Before introducing our rank invariant for persistent fundamental groups, we study the relationship between the \(Q\)-reduction functor and first homology. For \(Q\) abelian, the \(Q\)-reduction of the fundamental group
carries no information beyond first homology; that is, the \(Q\)-reduction is entirely determined by the  abelianization of the fundamental group.

\begin{prop}
\label{prop:abelianization-residual}
    If \(Q\) is abelian, then there is a natural isomorphism \(R_Q(G)\cong R_Q(G^{\operatorname{ab}})\).
    In particular, for path-connected \(X\), we have a natural surjection \(H_1(X)\twoheadrightarrow R_Q(\pi_1(X))\).

\begin{proof}
    Any homomorphism \(f\colon G\to Q\) factors uniquely through \(G^{\operatorname{ab}}\) as \(f = \widehat{f}\circ\pi\)
    where \(\pi\) is the natural projection \(G\twoheadrightarrow G^{\operatorname{ab}}\).
    This means that \([G,G]\subseteq\ker f\), so \([G,G]\subseteq J_Q(G)\).

    Also, we get a bijection \(f\mapsto\widehat{f}\) between 
    \(\operatorname{Hom}(G,Q)\) and \(\operatorname{Hom} (G^{\operatorname{ab}},Q)\). 
    This implies \(\ker\widehat{f} = \ker f/[G,G]\), which means that \(J_Q(G)/[G,G] = J_Q(G^{\operatorname{ab}})\).
    Hence \(R_Q(G) \cong R_Q(G^{\operatorname{ab}})\) since
    \[
        R_Q(G)=G/J_Q(G)
        \cong 
        G^{\operatorname{ab}}\big/\big(J_Q(G)/[G,G]\big)
        = 
        R_Q(G^{\operatorname{ab}}).
    \]
    The second claim follows from the isomorphism \(\pi_1(X)^{\operatorname{ab}}\cong H_1(X)\). The isomorphism is induced by the canonical abelianization map, which is natural in \(G\) and so compatible with group homomorphisms.
\end{proof}
\end{prop}

\begin{prop}
\label{prop:C_n}
    For all \(n \geq 2\) and \(G\) a finitely generated abelian group, there is a natural isomorphism \(R_{C_n}(G) \cong G \otimes_{\mathbb{Z}} C_n\).
\begin{proof}
    We observe that $nG \subseteq J_{C_n}(G)$. Indeed, for all $g$ in $G$ and $f \colon G \to C_n$, $f(ng) = nf(g) = 0$. Conversely, consider the quotient $G / nG$. This quotient is a finitely generated $C_n$-module, and so its decomposition is of the form $C_{q_1} \oplus \cdots \oplus C_{q_r}$ where each $q_i$ divides $n$. Given a nonzero element $v$ of $G / nG$, we can express it in coordinates $(v_1, \ldots, v_r)$ according to the decomposition. Since $v$ is nonzero, there exists $i$ such that $v_i$ is nonzero. We compose the injective homomorphism (nonzero map) \(C_{q_i} \hookrightarrow C_n\) with the projection $G / nG \to C_{q_i}$ to construct a $C_n$-linear functional $\ell \colon G / nG \to C_n$ such that $\ell(v) \neq 0$. Composing $\ell$ with the quotient map $G \twoheadrightarrow G / nG$, we have thus shown that every element in $G \setminus nG$ is sent nontrivially to $C_n$ by some map $G \to C_n$. Therefore $J_{C_n}(G) \subseteq nG$. By double inclusion, we have $J_{C_n}(G) = nG$, so
    \[
        R_{C_n}(G) = G / nG = G \otimes (\mathbb{Z} / n \mathbb{Z}) = G \otimes C_n.
    \]
    The second isomorphism is the canonical isomorphism induced by \(g + nG \mapsto g \otimes \overline{1}\). Since every homomorphism \(f:G \to H\) of abelian groups satisfies \(f(nG) \subseteq nH\), these isomorphisms commute with the induced homomorphisms and are thus natural in \(G\). \qedhere
\end{proof}
\end{prop}

\begin{cor}
\label{cor:Cn-homology}
    For all \(n \geq 2\) and \(X\) a pointed, path-connected space with finitely generated fundamental group, there is a natural isomorphism \(R_{C_n}(\pi_1(X)) \cong H_1(X; C_n)\).

    \begin{proof}
    By \cref{prop:abelianization-residual}, $R_{C_n}(\pi_1(X)) \cong R_{C_n}(\pi_1(X)^{\operatorname{ab}}) \cong R_{C_n}(H_1(X; \mathbb{Z}))$. By \cref{prop:C_n} and the universal coefficient theorem,
    \[
        R_{C_n}(H_1(X; \mathbb{Z})) \cong H_1(X; \mathbb{Z}) \otimes C_n \cong H_1(X; C_n).
    \]
    Since all the isomorphisms are natural, their composition gives an isomorphism that is natural in \(X\). \qedhere
\end{proof}
\end{cor}

\subparagraph{The \(Q\)-Rank Invariant.} Functorality allows us to apply the \(Q\)-reduction to persistent fundamental groups. In particular, given a filtration of pointed topological spaces \(X: P \to \mathbf{Top}_*\) with finitely generated fundamental groups, \Cref{prop:q-functor} gives a persistence functor with finite group values:
\(
    R_Q\circ\pi_1\circ X:
    P\longrightarrow\mathbf{FinGrp}.
\)
Set \(G_i = \pi_1(X_i)\) and \(\varphi_{i,j}: G_i \to G_j\) to be the structure homomorphisms of the persistent fundamental group. Then we obtain the
induced homomorphisms \(R_Q(\varphi_{i,j}): R_Q(G_i) \longrightarrow R_Q(G_j)\) for every \(i\leq j\) in \(P\). Since \(Q\)-reductions are finite, the cardinalities of the images of the induced homomorphisms are natural summaries of the persistence functor. The following result shows how these cardinalities relate to the classical rank invariant for persistent homology.

\begin{prop}
\label{cor:log-connection}
    Let \(p\) be a prime and let \(X \colon P \to \mathbf{Top}_*\) be a filtration. For all \(i \leq j\) in \(P\), we have that \(\log_p |\operatorname{im} R_{C_p}(\pi_1 (X_i)) \to R_{C_p}(\pi_1 (X_j))|\) is equal to the persistent Betti number \(\beta_1^{i, j}\) over the field \(\mathbb{F}_p\).

\begin{proof}
By the naturality of the isomorphism in \Cref{cor:Cn-homology}, we have the commutative diagram
\[
    \begin{tikzcd}
        R_{C_p}(G_i)
        \arrow[r,"R_{C_p}(\varphi_{i,j})"]
        \arrow[d,"\cong"']
        &
        R_{C_p}(G_j)
        \arrow[d,"\cong"]
        \\
        H_1(X_i;\mathbb{F}_p)
        \arrow[r,"H_1(\iota_{i,j})"']
        &
        H_1(X_j;\mathbb{F}_p).
    \end{tikzcd}
\]
In particular, the images of the horizontal homomorphisms are isomorphic. Since the cardinality of a finite-dimensional \(\mathbb{F}_p\)-vector space \(V\) is \(p^{\dim_{\mathbb{F}_p}V}\), we have \(\left|\operatorname{im}
        R_{C_p}(\varphi_{i,j})\right|
        =p^{\beta_1^{i,j}}\), and then take logarithms to base \(p\) to get the result.
\end{proof}
\end{prop}

\Cref{cor:log-connection} motivates a logarithmic normalization of the image cardinality: taking logarithms converts cardinality into dimension in the case of vector spaces over finite prime fields. We can use this observation to propose a family of rank invariants parameterized by finite groups.

\begin{definition}
\label{def:q-rank}
Let \(Q\) be a nontrivial finite group and let \(f: G \to H\) be a homomorphism between finitely generated groups. 
\begin{itemize}
\item The \emph{\(Q\)-size} of \(f\) is the cardinality of the image of $R_Q(f)$:
\[
    \operatorname{size}_Q(f) \coloneq \left\lvert\;
        \operatorname{im}(R_Q(f) \colon R_Q(G) \to R_Q(H)) 
    \;\right\rvert.
\]
\item The \emph{\(Q\)-size invariant} of a filtration \(X \colon P \to \mathbf{Top}_*\) is the function
\[
    s_Q = s_Q^X \colon \operatorname{Int}(P) \rightarrow \mathbb{Z}_{\geq 1},
    \qquad
    (i,j) \mapsto \operatorname{size}_Q(\varphi_{i,j}).
\]
\item The \emph{\(Q\)-rank invariant} of a filtration \(X \colon P \to \mathbf{Top}_*\) is the function
\[
    r_Q = r_Q^X \coloneq \mathord{\log_{|Q|}} \circ s_Q \colon \operatorname{Int}(P) \to \mathbb{R}_{\geq 0}.
\]
\end{itemize}
\end{definition}

In particular, the diagonal values of the \(Q\)-rank invariant satisfy \(s_Q(i,i)=|R_Q(G_i)|\); off-diagonal values measure how much of the structure detectable by \(Q\) at index \(i\) survives at index \(j\). \(r_Q(i,j)=0\) if and only if the image of \(R_Q(\varphi(i,j))\) is trivial.

Unlike the usual rank invariant for persistent homology, the \(Q\)-rank invariant is not necessarily integer-valued, though \Cref{cor:log-connection} shows that \(r_{C_p}\) coincides exactly with the usual rank invariant for persistent homology over \(\mathbb{F}_p\).

\subparagraph{Structural Properties.} Two structural properties that are inherent to the classical rank invariant for persistent homology carry over to the \(Q\)-invariant: monotonicity and the four-point inequality. These properties carry over from the corresponding properties of the \(Q\)-size invariant.

\begin{theorem}
\label{thm:q-rank-properties}
Let \(Q\) be a nontrivial finite group and let \(i_1 \leq i_2 \leq j_1 \leq j_2\) in \(P\). Then the following hold:
\begin{enumerate}
\item \emph{Monotonicity:} \[r_Q(i_1, j_2) \leq r_Q(i_2, j_1).\]
\item \emph{Four-point inequality:}
\begin{equation}
\label{eq:add_4pt}
r_Q(i_1, j_2) + r_Q(i_2, j_1) \geq r_Q(i_1, j_1) + r_Q(i_2, j_2).
\end{equation}
\end{enumerate}
\end{theorem}

\begin{proof}
Set \(I(i,j) := \operatorname{im} R_Q(\varphi_{i,j}) \leq R_Q(G_j)\). By functoriality, we have the following commutative diagram of groups:
    \[
        \begin{tikzcd}
            I(i_1,j_1)
              \arrow[r, hook]
              \arrow[d, two heads]
            & I(i_2,j_1)
              \arrow[d, two heads, "f"]
            \\
            I(i_1,j_2)
              \arrow[r, hook]
            & I(i_2,j_2)
        \end{tikzcd}
    \]
The horizontal maps are inclusions and the vertical maps are surjections. Taking cardinalities gives us
\[
s_Q(i_1, j_2) \leq s_Q(i_1, j_1) \leq s_Q(i_2, j_1);
\]
monotonicity of \(r_Q\) follows by taking logarithms.

For the four-point inequality, the surjection \(f\) induces a surjection of the left coset sets
\[
\overline{f} \colon \begin{array}[t]{ccc}
I(i_2, j_1)/I(i_1, j_1) & \twoheadrightarrow & I(i_2, j_2)/I(i_1, j_2) \\
gI(i_1, j_1) & \mapsto & f(g)I(i_1, j_2).
\end{array}
\]
This map is well-defined since \(f(I(i_1,j_1))=I(i_1,j_2)\); it is also surjective since \(f\) is surjective. Taking cardinalities and applying Lagrange's theorem gives
\[
\frac{s_Q(i_2, j_1)}{s_Q(i_1, j_1)} \geq \frac{s_Q(i_2, j_2)}{s_Q(i_1, j_2)}.
\]
By rearranging, we get the \emph{multiplicative four-point inequality} for the \(Q\)-size invariant,
\begin{equation}
\label{eq:mult_4pt}
s_Q(i_1,j_2)s_Q(i_2,j_1) \geq s_Q(i_1,j_1)s_Q(i_2,j_2).
\end{equation}
Taking logarithms with base \(|Q|\) gives the \emph{additive four-point inequality} \eqref{eq:add_4pt} for the \(Q\)-rank invariant, as desired.
\end{proof}

\begin{remark}
Notice that the \(Q\)-size invariant also satisfies the additive four-point inequality \eqref{eq:add_4pt}. For \(i_1\leq i_2\leq j_1\leq j_2\), the multiplicative four-point inequality \eqref{eq:mult_4pt} shown in the proof together with monotonicity gives
\begin{align*}
s_Q(i_2, j_1) - s_Q(i_1, j_1) & = s_Q(i_1, j_1) \left(\frac{s_Q(i_2, j_1)}{s_Q(i_1, j_1)} - 1\right)\\
& \geq s_Q(i_1, j_2)\left(\frac{s_Q(i_2, j_2)}{s_Q(i_1, j_2)} - 1\right)\\
& = s_Q(i_2, j_2) - s_Q(i_1, j_2).
\end{align*}
Rearranging gives us \(s_Q(i_1, j_2) + s_Q(i_2, j_1) \geq s_Q(i_1, j_1) + s_Q(i_2, j_2).\)
\end{remark}

An alternative numerical summary of the \(Q\)-reduced persistence functor would follow the notion of generating group rank discussed in \Cref{sec:group_rank}: \(d(\operatorname{im}R_Q(\varphi_{i,j}))\). This quantity is integer-valued and computable for finite groups, but requires determining the minimum cardinality of a generating set rather than the order of the image group. Our choice of logarithmic cardinality is motivated by its agreement with the classical rank invariant for persistent homology for prime cyclic target groups and its structural properties given in \Cref{thm:q-rank-properties}, which the generating rank does not satisfy, in general.

\begin{remark}
    We can relate the $Q$-rank $r_Q(G)$ and rank $d(G)$ of a finitely presented group $G$ as follows. The evaluation map $\Phi$ (see proof of \cref{prop:q-functor}) embeds \(R_Q(G)\) into the direct product \(Q^{\operatorname{Hom}(G,Q)}\). Since every homomorphism $G \to Q$ is determined by its values on a generating set, we have \(|\operatorname{Hom}(G,Q)|\leq |Q|^{d(G)}\). Combining these observations, we get the following inequality:
    \[
        r_Q(G) = \log_{|Q|}|R_Q(G)| \leq |\operatorname{Hom}(G,Q)| \leq |Q|^{d(G)}.
    \]
\end{remark}

\subparagraph{Weighted Barcode Representation.} The structural properties from \Cref{thm:q-rank-properties} allow us to extend the classical barcode representation of rank invariants to the \(Q\)-rank invariant in single-parameter persistence. The barcode is obtained directly from $r_Q$, without applying the functor $L$. 

Here, we consider filtrations \(X:\mathbb{R} \to \mathbf{Top}_*\) with finitely generated fundamental groups where \(M^X=R_Q\circ\pi_1\circ X\) is constructible and trivial for sufficiently small parameters.

\begin{definition}[Weighted barcode]
\label{def:weighted-barcode}
Let \(Q\) be a nontrivial finite group and let \(t_1<\cdots<t_m\) be constructibility values of \(M^X\), with \(t_0<t_1\) such that \(M^X(t_0)=1\). Denote by
\(
    \mathcal{I}
    :=\{[b,d): b\in\mathbb{R},\
    d\in\mathbb{R}\cup\{\infty\},\ b<d\}
\)
the set of nonempty, left-closed, right-open intervals
with finite birth times. The \emph{weighted barcode} of the \(Q\)-rank
invariant is the function
\[
    \mu_Q^X \colon \operatorname{Int}(\mathbb{R})
    \to\mathbb{R}_{\geq 0}
\]
obtained by M\"{o}bius inversion \cite[Section~3.2]{bergomi2020rank} of \(r_Q^X\):
\begin{align*}
    \mu_Q^X([t_a,t_b)) &= r_Q^X(t_a,t_{b-1})-r_Q^X(t_{a-1},t_{b-1})-r_Q^X(t_a,t_b)+r_Q^X(t_{a-1},t_b),
\end{align*}
for \(1\leq a<b\leq m\), and
\(
    \mu_Q^X([t_a,\infty))
    =
    r_Q^X(t_a,t_m)-r_Q^X(t_{a-1},t_m)
\)
for \(1\leq a\leq m\), with all other weights
set to zero.
\end{definition}

Nonnegativity of the weights follows from
\Cref{thm:q-rank-properties}. The Möbius inversion satisfies, for all \(i \leq j\),
\begin{equation}
\label{eq:qrank-weighted-reconstruction}
r_Q^X(i,j)=\sum_{b\leq i\leq j<d}\mu_Q^X([b,d)).
\end{equation}
Thus, the weighted barcode and the $Q$-rank
invariant determine one another, and moreover, the
construction is independent of the choice of constructibility values. 

Unlike classical barcodes, the weights need not be integers: for \(Q=C_4\), a persistence functor equal to \(C_2\) on \([b,d)\) and trivial elsewhere gives a weight of \(\log_4 2=1/2\) on \([b,d)\).

\subparagraph{Stability.} To study the stability of the weighted barcode representation, we consider an extension of the classical bottleneck distance for nonnegative real weights.

\begin{definition}[Weighted bottleneck distance]
\label{def:qrank-weighted-bottleneck}
Let $\mu,\nu:\mathcal{I}\to\mathbb{R}_{\geq 0}$
be weighted barcodes with finite support.
For intervals $I=[b,d)$ and $J=[b',d')$ in
$\mathcal{I}$, define the interval length
$\ell(I)=d-b$ and the endpoint distance
\(
    \delta_\infty(I,J)
    :=\max\{|b-b'|,|d-d'|\},
\)
with the conventions $|\infty-\infty|=0$
and $|\infty-d|=\infty$ for finite $d$.

An \emph{$\varepsilon$-matching} between $\mu$
and $\nu$ is a collection of nonnegative real
numbers $\gamma(I,J)$ indexed by
$I\in\operatorname{supp}(\mu)$ and
$J\in\operatorname{supp}(\nu)$, satisfying
\begin{gather*}
    \sum_J\gamma(I,J)\leq\mu(I),\qquad
    \sum_I\gamma(I,J)\leq\nu(J),\\
    \gamma(I,J)>0
    \ \Longrightarrow\
    \delta_\infty(I,J)\leq\varepsilon,\\
    \ell(I)>2\varepsilon
    \ \Longrightarrow\
    \sum_J\gamma(I,J)=\mu(I),\\
    \ell(J)>2\varepsilon
    \ \Longrightarrow\
    \sum_I\gamma(I,J)=\nu(J).
\end{gather*}
The \emph{weighted bottleneck distance} between
$\mu$ and $\nu$ is defined as
\[
    d_B^{\mathrm{wt}}(\mu,\nu)
    :=\inf\{\varepsilon\geq 0:
    \text{an $\varepsilon$-matching exists}\},
\]
with the convention $\inf \emptyset =\infty$.
\end{definition}

The weighted bottleneck distance generalizes the
classical bottleneck distance by allowing the weight
of an interval to be split among several
matches. Unmatched weight can be sent to the diagonal at cost
$\ell(I)/2$. For finite death times, this is the discrete optimal partial
transport distance $\mathrm{OT}_{\infty}$ with the $\ell^\infty$ ground
metric~\citep{divol2021understanding}. For integer weights it agrees with
the usual bottleneck distance, by integrality of bipartite flows.

The following result gives the stability of the weighted barcode representation with respect to interleavings of persistent fundamental groups, by relating the
weighted bottleneck distance to the interleaving
and erosion distances (see \Cref{subsec:distances}).

\begin{theorem}[Stability of the weighted barcode]
\label{prop:qrank-weighted-stability}
Let $X,Y\colon\mathbb R\to\mathbf{Top}_*$ satisfy the assumptions above.
Then
\[
d_E(r_Q^X,r_Q^Y)
\leq d_B^{\mathrm{wt}}(\mu_Q^X,\mu_Q^Y)
\leq d_I(M^X,M^Y)
\leq d_I(\pi_1\circ X,\pi_1\circ Y).
\]
\end{theorem}

\Cref{prop:qrank-weighted-stability} guarantees
robustness of the weighted barcode representation
under perturbations of the underlying metric space.

The proof of \Cref{prop:qrank-weighted-stability} is divided into lemmas.
The first and third inequalities follow from short direct arguments.
For the middle inequality, we follow the \emph{box-and-interpolation strategy} \cite[Lemma~3 and the proof of Theorem~2]{bergomi2020rank}, 
with the groups and the matching of real weights constructed explicitly.
The argument has four steps: a bound on the weights of rectangles under interleavings (\cref{lem:stab-box}); 
a weighted matching for sufficiently small interleaving parameters (\cref{lem:stab-local}); 
a family of intermediate diagrams between two interleaved diagrams (\cref{lem:stab-interp}); 
and an extension of the local matchings along this family (\cref{lem:stab-global}).

These four lemmas assume that the diagrams are trivial at sufficiently large parameters; 
the proof of \Cref{prop:qrank-weighted-stability} removes this assumption by truncation.

\begin{lemma}[First inequality]\label{lem:stab-erosion}
    \(d_E(r^X_Q,\, r^Y_Q)\leq d_B^{\mathrm{wt}}(\mu^X_Q,\, \mu^Y_Q)\).
\end{lemma}
\begin{proof}
    Let $\gamma$ be a weighted $\delta$-matching between
    $\mu_Q^X$ and $\mu_Q^Y$. Every interval $[b,d)$ contributing to
    $r_Q^X(i-\delta,\, j+\delta)$ has $b\leq i-\delta$ and
    $d>j+\delta$, hence length greater than $2\delta$ and all its
    weight matched. Each interval $[b',d')$ receiving this weight has
    $b'\leq b+\delta\leq i$ and $d'\geq d-\delta>j$.
    The target weight bounds and
    \eqref{eq:qrank-weighted-reconstruction} therefore give
    $r_Q^X(i-\delta,\, j+\delta)\leq r_Q^Y(i,j)$.
    Exchanging $X,Y$ and taking the infimum over matching costs proves
    $d_E(r_Q^X,\, r_Q^Y)\leq
    d_B^{\mathrm{wt}}(\mu_Q^X,\, \mu_Q^Y)$.
\end{proof}

\begin{lemma}[Third inequality]\label{lem:stab-functor}
    \(d_I(M^X,M^Y)\leq d_I(\pi_1\circ X,\pi_1\circ Y)\).
\end{lemma}
\begin{proof}
    Applying the functor $R_Q$ to any
    $\delta$-interleaving between
    $\pi_1\circ X$ and $\pi_1\circ Y$ preserves naturality and the
    interleaving identities. Thus $M^X,M^Y$ are also
    $\delta$-interleaved, and taking the infimum gives
    $d_I(M^X,M^Y)\leq d_I(\pi_1\circ X,\pi_1\circ Y)$.
\end{proof}

\begin{lemma}[Weights in rectangles]\label{lem:stab-box}
    Let \(X,Y\) be as in \Cref{prop:qrank-weighted-stability}, 
    put \(F=M^X\) and \(G=M^Y\), and write \(\mu_F(R)\) for the total weight of \(\mu^X_Q\) on endpoint pairs in \(R\); 
    likewise for \(\mu_G\).
    If \(F,G\) are \(\delta\)-interleaved and \(R=(a,b]\times(c,d]\) with \(a<b\), \(c<d\) and \(b+\delta<c-\delta\), 
    then \(\mu_F(R)\leq\mu_G(R^\delta)\), 
    where \(R^\delta\coloneq(a-\delta,\, b+\delta]\times(c-\delta,\, d+\delta]\).
\end{lemma}
\begin{proof}
    Identify $[b,d)$ with its endpoint pair $(b,d)$. For a set $A$ of
endpoint pairs, $\mu_F(A)$ denotes the sum of the corresponding
interval weights; use the same convention for $\mu_G$.
For $R=(a,b]\times(c,d]$, where $a<b\leq c<d$, reconstruction gives
\[
\mu_F(R)=r_F(b,c)-r_F(a,c)-r_F(b,d)+r_F(a,d).
\]
If $F,G$ are $\delta$-interleaved, define
\[
R^\delta=(a-\delta,\, b+\delta]\times(c-\delta,\, d+\delta].
\]
Whenever $b+\delta<c-\delta$, we claim that
\begin{equation}
\label{eq:qrank-new-box}
\mu_F(R)\leq\mu_G(R^\delta).
\end{equation}
The interleaving gives the chain shown in
\cref{fig:qrank-new-box}. Its composites are the required structure
maps by naturality and the interleaving identities.
Number these eight groups $1,\ldots,8$, and add the trivial group
at positions $0$ and $9$. Let $m_{i,j}\geq0$ be the M\"obius weight
of $[i,j)$ in this finite chain, using the same image-order formula.
Then
\[
\mu_F(R)=m_{3,7},\qquad
\mu_G(R^\delta)=\sum_{i=2}^{4}\sum_{j=6}^{8}m_{i,j}.
\]
The second sum contains the first term, proving
\eqref{eq:qrank-new-box}. The same estimate holds with $F,G$
exchanged. We use it only when the expanded rectangle stays
strictly above the diagonal.

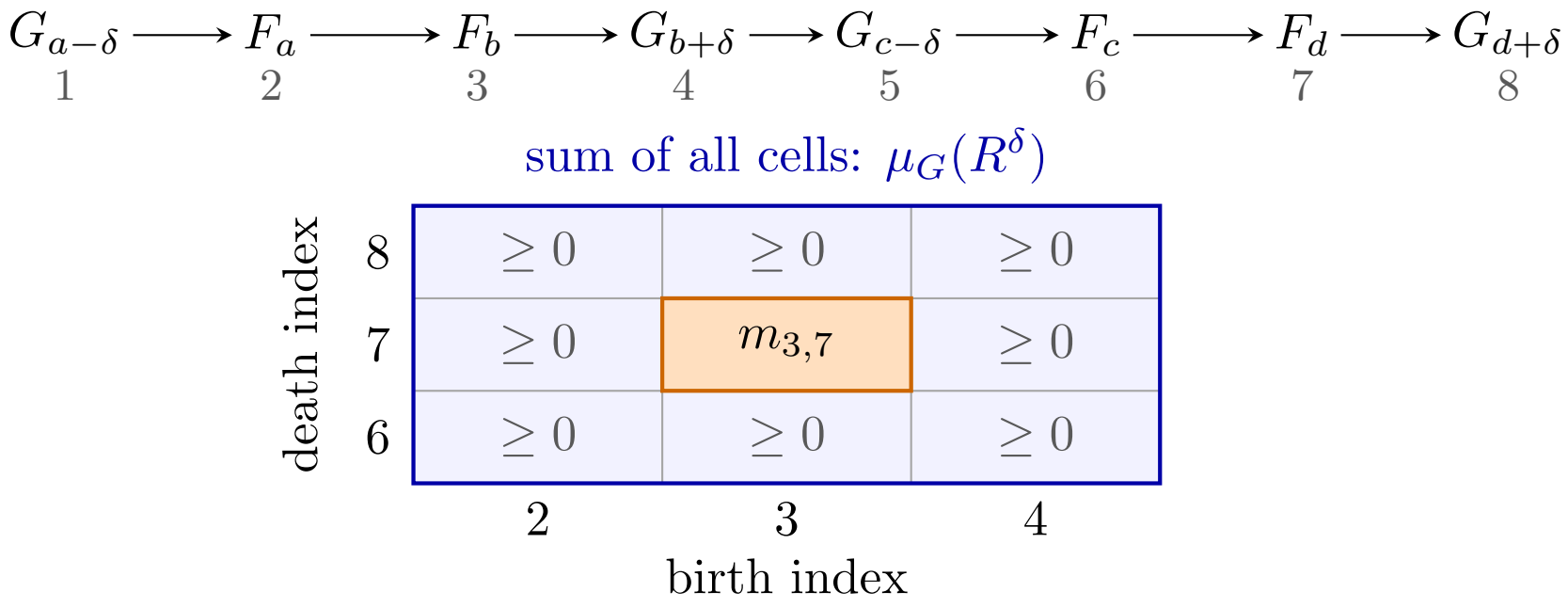
\begin{figure}[htbp]
\centering
\begin{tikzpicture}[>=stealth,font=\small,
  chain/.style={inner sep=2pt},
  index/.style={font=\footnotesize,text=black!65}]
  \node[chain] (v1) at (0,0) {$G_{a-\delta}$};
  \node[chain] (v2) at (1.45,0) {$F_a$};
  \node[chain] (v3) at (2.90,0) {$F_b$};
  \node[chain] (v4) at (4.35,0) {$G_{b+\delta}$};
  \node[chain] (v5) at (5.80,0) {$G_{c-\delta}$};
  \node[chain] (v6) at (7.25,0) {$F_c$};
  \node[chain] (v7) at (8.70,0) {$F_d$};
  \node[chain] (v8) at (10.15,0) {$G_{d+\delta}$};
  \foreach \i/\j in {1/2,2/3,3/4,4/5,5/6,6/7,7/8}
    \draw[->] (v\i) -- (v\j);
  \foreach \i/\x in
    {1/0,2/1.45,3/2.90,4/4.35,5/5.80,6/7.25,7/8.70,8/10.15}
    \node[index] at (\x,-.35) {\i};
  \begin{scope}[shift={(2.45,-3.15)}]
    \fill[blue!5] (0,0) rectangle (5.25,1.95);
    \fill[orange!25] (1.75,.65) rectangle (3.50,1.30);
    \draw[black!35] (0,0) grid[xstep=1.75,ystep=.65] (5.25,1.95);
    \draw[blue!65!black,thick] (0,0) rectangle (5.25,1.95);
    \draw[orange!80!black,thick] (1.75,.65) rectangle (3.50,1.30);
    \foreach \x/\lab in {.875/2,2.625/3,4.375/4}
      \node at (\x,-.25) {\lab};
    \foreach \y/\lab in {.325/6,.975/7,1.625/8}
      \node at (-.25,\y) {\lab};
    \node at (2.625,-.65) {birth index};
    \node[rotate=90] at (-.80,.975) {death index};
    \foreach \x/\y in
      {.875/.325,2.625/.325,4.375/.325,.875/.975,4.375/.975,
       .875/1.625,2.625/1.625,4.375/1.625}
      \node[text=black!65] at (\x,\y) {$\geq0$};
    \node at (2.625,.975) {$m_{3,7}$};
    \node[text=blue!65!black] at (2.625,2.30)
      {sum of all cells: $\mu_G(R^\delta)$};
  \end{scope}
\end{tikzpicture}
\caption{The central cell has weight $m_{3,7}=\mu_F(R)$.
The enlarged rectangle counts all nine nonnegative cells, giving
$\mu_F(R)\leq\mu_G(R^\delta)$.}
\label{fig:qrank-new-box}
\end{figure}
\end{proof}

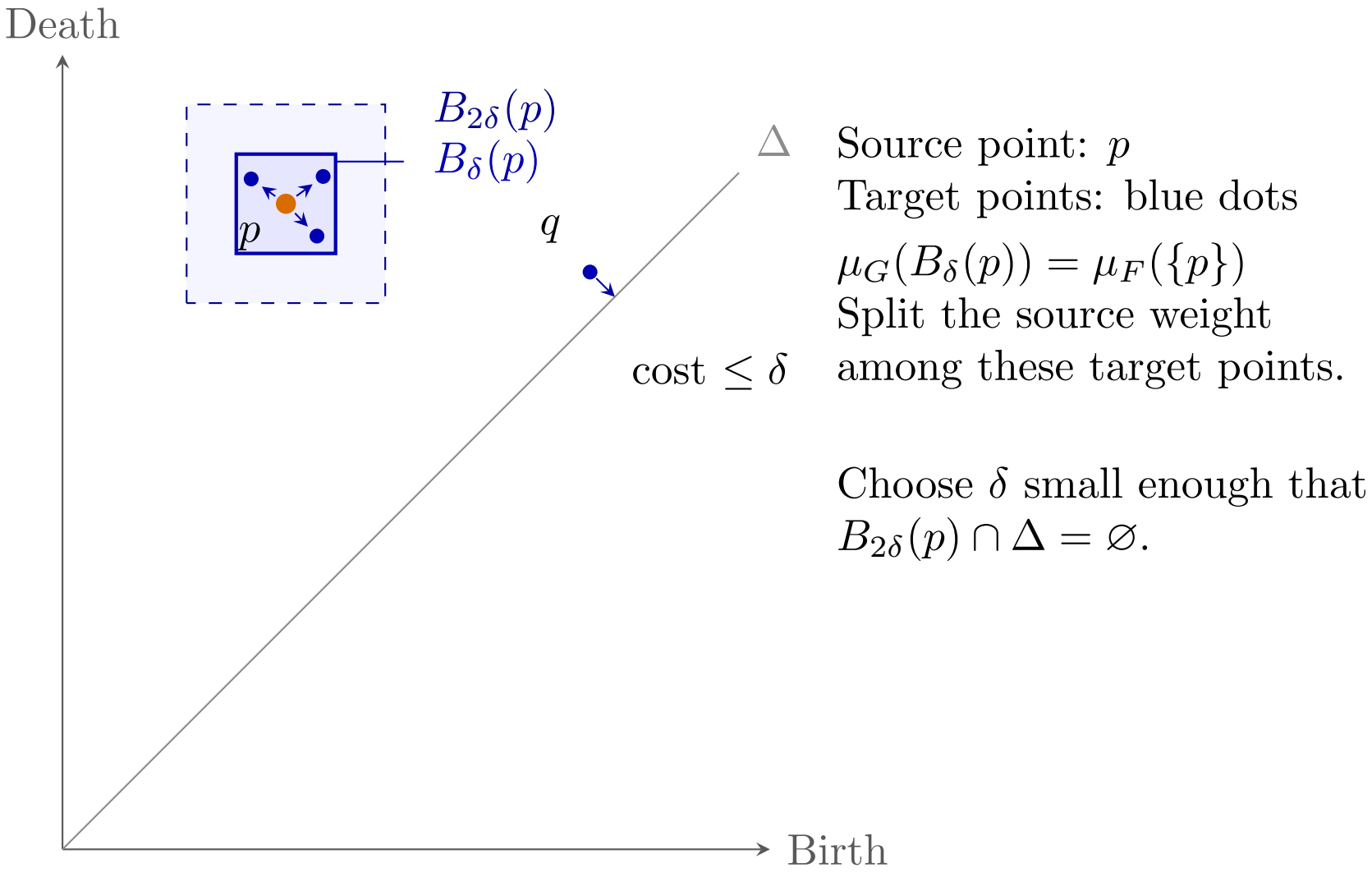
\begin{figure}[tbp]
\centering
\begin{tikzpicture}[>=stealth,font=\small]
  \draw[->,black!65] (0,0) -- (5.7,0) node[right] {Birth};
  \draw[->,black!65] (0,0) -- (0,6.4) node[above] {Death};
  \draw[black!45] (0,0) -- (5.45,5.45)
    node[above right] {$\Delta$};
  \fill[blue!4] (1.0,4.4) rectangle (2.6,6.0);
  \draw[blue!55!black,dashed] (1.0,4.4) rectangle (2.6,6.0);
  \fill[blue!10] (1.4,4.8) rectangle (2.2,5.6);
  \draw[blue!70!black,thick] (1.4,4.8) rectangle (2.2,5.6);
  \node[anchor=west,text=blue!55!black] at (2.85,5.95)
    {$B_{2\delta}(p)$};
  \node[anchor=west,text=blue!70!black] at (2.85,5.54)
    {$B_\delta(p)$};
  \draw[blue!70!black] (2.2,5.54) -- (2.75,5.54);
  \coordinate (p) at (1.8,5.2);
  \coordinate (q1) at (1.52,5.40);
  \coordinate (q2) at (2.05,4.94);
  \coordinate (q3) at (2.10,5.42);
  \foreach \q in {q1,q2,q3}
    \draw[->,blue!65!black,shorten >=3pt,shorten <=3pt]
      (p) -- (\q);
  \foreach \q in {q1,q2,q3}
    \fill[blue!70!black] (\q) circle (1.7pt);
  \fill[orange!85!black] (p) circle (2.3pt);
  \node[anchor=north east] at (1.73,5.18) {$p$};
  \node[align=left,anchor=west] at (6.1,5.45)
    {Source point: $p$\\Target points: blue dots};
  \node[align=left,anchor=west] at (6.1,4.30)
    {$\mu_G(B_\delta(p))=\mu_F(\{p\})$\\
     Split the source weight\\among these target points.};
  \node[align=left,anchor=west] at (6.1,2.70)
    {Choose $\delta$ small enough that\\
     $B_{2\delta}(p)\cap\Delta=\varnothing$.};
  \coordinate (short) at (4.25,4.65);
  \coordinate (diag) at (4.45,4.45);
  \fill[blue!70!black] (short) circle (1.7pt);
  \draw[->,blue!65!black,shorten <=2pt] (short) -- (diag);
  \node[anchor=south east] at (4.15,4.75) {$q$};
  \node[anchor=north west] at (4.45,4.13) {cost $\leq\delta$};
\end{tikzpicture}
\caption{Local matching with real weights.
The point $q$ illustrates unmatched target weight: this is allowed
only for intervals of length at most $2\delta$, whose diagonal
cost is at most $\delta$.}
\label{fig:qrank-new-local}
\end{figure}

\begin{lemma}[Local weighted matching]\label{lem:stab-local}
    Let \(F,G\) be as in \cref{lem:stab-box}, 
    and suppose \(F\) is trivial at sufficiently large parameters. 
    There is \(\eta_F>0\) such that \(d_B^{\mathrm{wt}}(\mu_F,\mu_G)\leq\delta\) 
    whenever \(0<\delta<\eta_F\) and \(F,G\) are \(\delta\)-interleaved.
\end{lemma}
\begin{proof}
    Write $\Delta=\{(t,t):t\in\mathbb R\}$.
The endpoint distance is
$\|(b,d)-(b',d')\|_\infty=\max\{|b-b'|,\, |d-d'|\}$.
Suppose first that $\mu_F$ is nonempty. Choose $\eta_F>0$ so that
every source interval has length greater than $8\eta_F$, and any
two distinct source points have endpoint distance greater than
$4\eta_F$.
Assume $0<\delta<\eta_F$ and that $F,G$ are
$\delta$-interleaved. For $p=(b,d)$, let
\[
B_\delta(p)=[b-\delta,\, b+\delta]\times[d-\delta,\, d+\delta].
\]
These closed squares are disjoint, and $B_{2\delta}(p)$ stays
strictly above $\Delta$ and contains no other source point.
In particular, a source point close to $\Delta$ forces a smaller
choice of $\delta$; the rectangle estimate is not applied across
the diagonal.

For sufficiently small $h>0$, set
$R_h=(b-h,\, b+h]\times(d-h,\, d+h]$.
Applying \eqref{eq:qrank-new-box} in both directions gives
\[
\mu_F(\{p\})=\mu_F(R_h)
\leq\mu_G(R_h^\delta)
\leq\mu_F(R_h^{2\delta})=\mu_F(\{p\}).
\]
As $h\downarrow0$, $R_h^\delta$ decreases to the closed square
$B_\delta(p)$. Finiteness of the barcode therefore gives
\begin{equation}
\label{eq:qrank-new-local-mass}
\mu_G(B_\delta(p))=\mu_F(\{p\}).
\end{equation}
This argument includes points on the boundary of $B_\delta(p)$.

Every target point $q$ whose interval has length greater than
$2\delta$ belongs to one of these squares. Otherwise, a sufficiently
small rectangle $C$ around $q$ has $C^\delta$ strictly above
$\Delta$ and containing no source point, contradicting
\[
0<\mu_G(C)\leq\mu_F(C^\delta)=0.
\]
Match each source point $p$ to the target points in $B_\delta(p)$,
assigning to each its full target weight.
Equation~\eqref{eq:qrank-new-local-mass} gives exactly the weight
of $p$, and disjointness prevents any target weight being used
twice. Every unmatched target interval has length at most
$2\delta$ and can be sent to the diagonal; see
\cref{fig:qrank-new-local}.
Thus this is a weighted $\delta$-matching.
If $\mu_F$ is empty, the same rectangle argument shows that all
target intervals have length at most $2\delta$, so the empty
matching suffices. We have proved that, for each fixed $F$, there
is $\eta_F>0$ such that
\begin{equation}
\label{eq:qrank-new-local}
0<\delta<\eta_F,\quad F,G\text{ $\delta$-interleaved}
\quad\Longrightarrow\quad
d_B^{\mathrm{wt}}(\mu_F,\mu_G)\leq\delta.
\qedhere
\end{equation}
\end{proof}

\begin{lemma}[Intermediate group diagrams]\label{lem:stab-interp}
    Let \(F,G\) be as in \cref{lem:stab-local}.
    Fix an \(\varepsilon\)-interleaving \(\alpha_t\colon F_t\to G_{t+\varepsilon}\), \(\beta_t\colon G_t\to F_{t+\varepsilon}\), with \(\varepsilon>0\).
    For \(s\in[0,\varepsilon]\), define
    \[
        H_s(t)=\bigl\{(x,y)\in F_{t+s}\times G_{t+\varepsilon-s} :
        \alpha_{t+s}(x)=G_{t+\varepsilon-s,\, t+\varepsilon+s}(y),\
        \beta_{t+\varepsilon-s}(y)=F_{t+s,\, t+2\varepsilon-s}(x)\bigr\}.
    \]
    Then \(H_s\) is constructible and is trivial at sufficiently small and sufficiently large parameters, 
    and its values still embed into finite powers of \(Q\).
    Moreover, \(H_0\cong F\), \(H_\varepsilon\cong G\), and \(H_s,H_u\) are \(\lvert s-u\rvert\)-interleaved.
\end{lemma}
\begin{proof}
    Fix an $\varepsilon$-interleaving
$\alpha_t:F_t\to G_{t+\varepsilon}$,
$\beta_t:G_t\to F_{t+\varepsilon}$, with $\varepsilon>0$.
For $s\in[0,\varepsilon]$, define
\[
\begin{split}
H_s(t)=\bigl\{(x,y)\in F_{t+s}\times G_{t+\varepsilon-s}:\quad
&\alpha_{t+s}(x)
 =G_{t+\varepsilon-s,\, t+\varepsilon+s}(y),\\
&\beta_{t+\varepsilon-s}(y)
 =F_{t+s,\, t+2\varepsilon-s}(x)\bigr\}.
\end{split}
\]
The parameter $t$ is the original filtration parameter, while $s$
indexes the intermediate diagrams. Each defining equality is
preserved by multiplication and inverses, so $H_s(t)$ is a subgroup
of the displayed finite direct product. The componentwise structure
maps preserve these equalities by naturality.
Only finitely many translates of the constructibility values of
$F,G$ occur in this definition; between them the defining groups
and maps are carried isomorphically to one another.
Thus $H_s$ is constructible and is trivial at sufficiently small
and sufficiently large parameters.
Its values still embed into finite powers of $Q$.

At the endpoints, the interleaving identities give
\[
H_0(t)=\{(x,\alpha_t(x)):x\in F_t\},\qquad
H_\varepsilon(t)=\{(\beta_t(y),y):y\in G_t\}.
\]
Coordinate projection gives $H_0\cong F$ and
$H_\varepsilon\cong G$.
For $0\leq s\leq u\leq\varepsilon$, put $\delta=u-s$. The maps
\[
\begin{aligned}
H_s(t)&\longrightarrow H_u(t+\delta),&
(x,y)&\longmapsto(F_{t+s,\, t+s+2\delta}(x),y),\\
H_u(t)&\longrightarrow H_s(t+\delta),&
(x,y)&\longmapsto
(x,G_{t+\varepsilon-u,\, t+\varepsilon-u+2\delta}(y))
\end{aligned}
\]
preserve the defining equalities. For example, for the first map,
\[
\begin{aligned}
\alpha_{t+s+2\delta}F_{t+s,\, t+s+2\delta}(x)
&=G_{t+\varepsilon+s,\, t+\varepsilon+s+2\delta}
  \alpha_{t+s}(x)\\
&=G_{t+\varepsilon-s,\, t+\varepsilon+s+2\delta}(y).
\end{aligned}
\]
The second equality follows by factoring
$F_{t+s,\, t+2\varepsilon-s}$ through $F_{t+s+2\delta}$,
which is possible since $u\leq\varepsilon$.
The reverse map is checked symmetrically.
These maps are natural in $t$, and each composite advances both
coordinates by $2\delta$. Hence $H_s,H_u$ are
$|s-u|$-interleaved.
\end{proof}

\begin{lemma}[Extending the local matchings]\label{lem:stab-global}
    If \(F,G\) are as in \cref{lem:stab-box}, 
    trivial at sufficiently large parameters 
    and \(\varepsilon\)-interleaved, 
    then \(d_B^{\mathrm{wt}}(\mu_F,\mu_G)\leq\varepsilon\).
\end{lemma}
\begin{proof}
    Let $\mu_s$ be the M\"obius weighted barcode obtained from
\[
(a,b)\longmapsto
\log_{|Q|}|\operatorname{im}(H_s(a)\to H_s(b))|.
\]
All preceding finite-group calculations apply to $H_s$.
By \eqref{eq:qrank-new-local}, for each fixed $s$ there is
$\eta_s>0$ such that
\[
0<|u-s|<\eta_s
\quad\Longrightarrow\quad
d_B^{\mathrm{wt}}(\mu_s,\mu_u)\leq|s-u|.
\]
The radius $\eta_s$ may shrink when a source interval approaches
the diagonal. No uniform positive radius for all $s$ is required.
We use the triangle inequality for the weighted bottleneck distance
identified above \cite[Section~3.3]{divol2021understanding}.
Set
\[
S=\{t\in[0,\varepsilon]:
d_B^{\mathrm{wt}}(\mu_0,\mu_v)\leq v
\text{ for every }v\in[0,t]\},\qquad a=\sup S.
\]
The local estimate at $0$ shows that $S$ contains an initial
interval. Choose $v\in S$ with $0<a-v<\eta_a$. Then
\[
d_B^{\mathrm{wt}}(\mu_0,\mu_a)
\leq d_B^{\mathrm{wt}}(\mu_0,\mu_v)
    +d_B^{\mathrm{wt}}(\mu_v,\mu_a)
\leq v+(a-v)=a.
\]
All parameters below $a$ already satisfy the bound, so $a\in S$.
If $a<\varepsilon$, the local estimate at $a$ gives, for every
$u>a$ sufficiently close to $a$,
\[
d_B^{\mathrm{wt}}(\mu_0,\mu_u)
\leq a+(u-a)=u,
\]
contradicting the definition of $a$. Thus $a=\varepsilon$, and
\[
d_B^{\mathrm{wt}}(\mu_F,\mu_G)
=d_B^{\mathrm{wt}}(\mu_0,\mu_\varepsilon)\leq\varepsilon.
\qedhere
\]
\end{proof}

\begin{proof}[Proof of \Cref{prop:qrank-weighted-stability}]
    The first and third inequalities are \cref{lem:stab-erosion,lem:stab-functor}.
    It remains to prove the middle inequality.
    Put \(F=M^X\) and \(G=M^Y\), and first suppose that \(F,G\) are also trivial at sufficiently large parameters.

    By \cref{lem:stab-box}, an interleaving bounds the weight of each rectangle by the weight of its enlargement, 
    and \cref{lem:stab-local} turns this bound into a weighted \(\delta\)-matching for every sufficiently small \(\delta\).
    For an \(\varepsilon\)-interleaving with \(\varepsilon>0\), 
    \cref{lem:stab-interp} connects \(F\) and \(G\) by diagrams \(H_s\) to which \cref{lem:stab-local} applies, 
    and \cref{lem:stab-global} chains these local matchings to give \(d_B^{\mathrm{wt}}(\mu_F,\mu_G)\leq\varepsilon\).

    For general \(F,G\), choose \(T\) greater than their constructibility values plus \(3\varepsilon\).
    Replace both diagrams by the trivial group for \(t\geq T\), with trivial maps into those groups.
    The interleaving persists: each identity either involves only parameters below \(T\) or has a trivial target, and naturality is checked in the same way.
    The truncated barcodes replace \([b,\infty)\) by \([b,T)\) and leave all finite intervals unchanged.
    \Cref{lem:stab-global} gives a matching of cost at most \(\varepsilon\).
    
    For finite barcodes, only finitely many pairwise endpoint costs and interval half-lengths can occur as a matching cost, so its infimum is attained.
    Every interval ending at \(T\) has length greater than \(2\varepsilon\) and cannot match an interval with an original finite death.
    These intervals therefore match only to one another.
    Restoring their death endpoints to \(\infty\) preserves the matching and its cost.

    We have proved the bound for every \(\varepsilon>0\) admitting an interleaving.
    Taking the infimum gives
    \[
        d_B^{\mathrm{wt}}(\mu^X_Q,\, \mu^Y_Q)\leq d_I(M^X,M^Y).
    \]
    A \(0\)-interleaving is a natural isomorphism and gives identical weighted barcodes.
\end{proof}

\begin{cor}[Gromov--Hausdorff stability]
\label{cor:qrank-weighted-gh}
For finite pointed metric spaces $(A,a_0)$ and $(B,b_0)$, set
$X=\mathrm{VR}(A,a_0)$ and $Y=\mathrm{VR}(B,b_0)$. Then
\[
d_E(r_Q^X,\, r_Q^Y)
\leq d_B^{\mathrm{wt}}(\mu_Q^X,\, \mu_Q^Y)
\leq 2d_{GH}^{\mathrm{pt}}\bigl((A,a_0),\, (B,b_0)\bigr).
\]
If the metric spaces have a common vertex set $V$
and the same basepoint, then also
\[
d_B^{\mathrm{wt}}(\mu_Q^X,\,\mu_Q^Y)
\leq\max_{u,v\in V}|d_A(u,v)-d_B(u,v)|.
\]
\end{cor}

\begin{proof}
Apply \Cref{prop:qrank-weighted-stability,lem:rips-pi1-stability}.
For the second assertion, use the identity correspondence on $V$.
\end{proof}

\subsection{Corank}

While the \(Q\)-rank invariant captures information that is detectable by homomorphisms to finite groups, we get a complementary perspective on the structure of persistent fundamental groups via free quotients. We now turn to adapting the group-theoretic notion of corank (see \Cref{sec:group_rank}), which arises from geometric group theory, to the persistence setting.

\subparagraph{The Corank Invariant.}

Recall from \Cref{def:corank} that the corank of a finitely generated group is the maximal rank among its free quotients. To extend this notion to persistence, we consider the free quotients of the images of the structure homomorphisms of persistent fundamental groups.

\begin{definition}
    The \emph{corank} of a group morphism $f \colon G \to H$ is the corank of its image: \(\corank(f) \coloneq \corank(\im f)\) (see \cref{def:corank}).
    
    Let \(G \colon P \to \mathbf{Grp}\) be a functor. The \emph{corank invariant} of \(G\) is the function
    \[
    c^G \colon \begin{array}[t]{ccc}
        \operatorname{Int}(P) & \to & \mathbb{Z}_0 \\
        (i, j) & \mapsto & \operatorname{corank}(G_i \to G_j).
    \end{array}
    \]
    Let \(X \colon P \to \mathbf{Top}_*\) be a filtration of pointed spaces. The \emph{corank invariant} of \(X\) is the corank invariant of the functor \(\pi_1(X) \colon P \to \mathbf{Grp}\), and we write \(c^X \coloneq c^{\pi(X)}\).
\end{definition}

The diagonal values recover the classical corank of the fundamental groups at individual filtration values: \(c^X(i,i) = \operatorname{corank}(G_i).\) The off-diagonal values capture the largest free quotient of the subgroup of \(G_j\) arising as the image of \(G_i\) under the structure homomorphism. 

In order to study the properties of the corank, we will need the following lemma.

\begin{lemma}
\label{lem:F2-is-all-you-need}
    For all $n \geq 1$, there exists an injection $F_n \hookrightarrow F_2$.
\end{lemma}

\begin{proof}
    Let $F_2 = \langle a, b \rangle$. Then the elements $\{a^k b a^{-k} \mid 0 \leq k \leq n - 1\}$ freely generate a subgroup of $F_2$ of rank $n$. This gives us the desired injection $F_n \hookrightarrow F_2$.
\end{proof}

\subparagraph{Properties of the Corank Invariant.}

The corank invariant is structurally different in behavior from the \(Q\)-rank invariant. In particular, it retains monotonicity in the target parameter, but not necessarily in the source parameter. Also, the four-point inequality of the classical rank invariant does not necessarily hold.

\begin{prop}
\label{prop:corank_properties}
The corank invariant satisfies the following properties:
\begin{enumerate}
\item For all \(i \leq j \leq k\) in \(P\), \(c^X(i,k) \leq c^X(i,j)\).
\item Monotonicity does not hold in the source parameter, in general.
\item The additive four-point inequality \eqref{eq:add_4pt} does not hold, in general.
\end{enumerate}
\end{prop}

\begin{proof}
For \(i \leq j \leq k\), by functoriality, we have a surjective homomorphism \(\operatorname{im}\varphi_{i,j} \twoheadrightarrow \operatorname{im}\varphi_{i,k} \). Every free quotient of the target is therefore also a free quotient of the source, which gives the first claim.

For the second claim, consider the diagram
\[
F_3 \hookrightarrow F_2 \xrightarrow{\mathrm{id}} F_2,
\]
where the first map is an embedding of free groups. The corank of the composite is 3, while the corank of the second map is 2, which contradicts monotonicity in the source parameter.

Finally, for the third claim, consider the diagram
\[
\mathbb{Z} \xrightarrow{\iota_1}\mathbb{Z}^2 \xrightarrow{\mathrm{id}}\mathbb{Z}^2 \xrightarrow{p_2}\mathbb{Z},
\]
where $\iota_1$ is inclusion into the first coordinate and $p_2$ is projection onto the second coordinate. We index the four groups by \(i_1, i_2, j_1, j_2\) respectively, which gives
\[
c^X(i_1, j_2) + c^X(i_2, j_1) = 0 + 1 \qquad c^X(i_1, j_1) + c^X(i_2, j_2) = 1 + 1,
\]
which contradicts the four-point inequality \eqref{eq:add_4pt}.
\end{proof}

Notice that the four-point inequality already fails for diagrams of abelian groups. We can therefore see that this is not due to noncommutativity of persistent fundamental groups but highlights the fundamental difference in algebraic properties of corank and vector-space dimension.

Both diagrams can be realized by pointed maps between classifying spaces of the respective groups. Iteratively applying the mapping cylinder construction yields filtrations of pointed CW complexes inducing the desired diagrams of fundamental groups.

\subparagraph{Relationship to Homology.} Although the corank invariant does not generally share the same structural properties of the classical rank invariant, the two invariants can be related under additional assumptions on the fundamental groups.

\begin{prop}
\label{prop:corank-vs-Betti}
    Let \(X \colon P \to \mathbf{Top}_*\) be a filtration of topological spaces. For all \(i \leq j\) in \(P\) where \(\pi_1(X_j)\) is free, the corank invariant bounds the persistent Betti numbers from above:
    \[
    c^X(i,j)\geq\beta_1^{i,j},
    \]
    over any coefficient field \(\mathbb{F}\).
\end{prop}

\begin{proof}
    Given a morphism of finitely generated groups \(f \colon H \to F_n\), the image \(\im f\) is a free subgroup of \(F_n\), and so its corank coincides with its generating rank (\cref{ex:corank-abelian}). 

    Denote by \(\tilde{f} \colon \mathbb{Z}^m \to \mathbb{Z}^n\) the abelianization of the inclusion \(\im f \hookrightarrow F_n\). Then there is a surjection of groups \(\im f \twoheadrightarrow \im \tilde{f}\), so the generating rank of $\im f$ is greater or equal to the generating rank of $\im \tilde{f}$, which is equal to its abelian rank. 

    By the naturality of the universal coefficient theorem, the induced map on first homology with coefficients in \(\mathbb{F}\) is identified with \(\tilde{f}\otimes\mathrm{id}_{\mathbb{F}}\). Since this map factors through \(\operatorname{im}\tilde{f}\otimes_{\mathbb{Z}}\mathbb{F}\), we get
    \[
    \dim_{\mathbb{F}} \operatorname{im} (\tilde{f}\otimes\mathrm{id}_{\mathbb{F}}) \leq \operatorname{rank}_{\mathbb{Z}} (\operatorname{im}\tilde{f}) \leq \operatorname{corank}(\operatorname{im}f).
    \]
    We conclude by applying this result to the structure homomorphism \(\pi_1(X_i) \to \pi_1(X_j)\).
\end{proof}

\begin{example}
    Examples where the assumptions of \cref{prop:corank-vs-Betti} hold are filtered graphs and planar Vietoris--Rips complexes \citep{CdSEG2010}, which are homotopy equivalent to wedges of circles.
    
    The inequality in \cref{prop:corank-vs-Betti} can be strict. Consider a punctured torus \(X_1 = T^2 \setminus \operatorname{int}(D^2) \simeq S^1 \vee S^1\) and its boundary \(X_0 = \partial X_1 \simeq S^1\). We write their fundamental groups (with respect to any basepoint) as \(\pi_1(X_0) \cong \langle x \rangle\) and \(\pi_1(X_1) \cong \langle y, z \rangle\) such that the inclusion \(X_0 \hookrightarrow X_1\) sends \(x\) to \([y, z] = yzy^{-1}z^{-1}\).

    On the one hand, the image of the induced map of fundamental groups \(\pi_1(X_0) \to \pi_1(X_1)\) is \(\langle [y, z] \rangle\), so \(\corank(X)(0, 1) = 1\). On the other hand, the induced map on homology \(H_1(X_0; \mathbb{F}) \to H_1(X_1; \mathbb{F})\) sends the generator \([x]\) to \([y] + [z] - [y] - [z] = 0\), so its image is 0 and \(\beta_1^{0, 1} = 0\). Thus
\(
    \corank(X)(0, 1) > \beta_1^{0, 1}.
\)
\end{example}

\section{Algorithms and Computational Complexity}
\label{sec:algorithms}
We summarize in \cref{alg:qrank} how the \(Q\)-rank of the Vietoris--Rips filtration is computed,
and state the resulting upper complexity bound. 
We then identify cases where the corank is effectively computable.

\subsection{Computing the \texorpdfstring{\(Q\)}{Q}-Rank Invariant}
 We take as input a finite metric space \((V,d)\) with basepoint \(x_0\in V\), and a finite group \(Q\) given by its multiplication table. 
 The goal is to compute \(s_Q\) on all pairs \(i \leq j\) of filtration values.

\begin{algorithm}[H]
\caption{\textsc{PointCloudQSize}}\label{alg:qrank}
\begin{algorithmic}[1]
\Require finite metric space \((V,d)\), basepoint \(x_0 \in V\),
  finite group \(Q\) as multiplication table
\Ensure \(s_Q(i,j)\) for all \(0 \le i \le j \le m\)
\State Build the 2-skeleton of the Vietoris--Rips filtration \((X_i)_{i=0}^{m}\) from \((V,d)\)
\Comment{\(\mathcal{O}(n^3)\)}
\For{\(i = 0, \dots, m\)}\Comment{\(\mathcal{O}(n^2)\) iterations}
  \State Compute presentation \(P_i = \langle A_i \mid R_i \rangle\) of \(G_i = \pi_1(X_i)\)
  \Comment{\(\mathcal{O}(n^3)\)}
  \State \(C_i \leftarrow\) representatives of \(\operatorname{Hom}(G_i,Q) / \operatorname{Aut}(Q)\)
  \Comment{\(\mathcal{O}(\lvert Q\rvert^{n^2}n^3)\) by \cref{lem:orbit-enumeration}}
\EndFor
\For{\(0 \le i \le j \le m\)}\Comment{\(\mathcal{O}(n^4)\) iterations}
  \For{\(a \in A_i\)}\Comment{\(\mathcal{O}(n^2)\) iterations}
    \State Compute \(w_{i,j}(a)\in \langle A_j \rangle\) representing \(\varphi_{i,j}([a]) \in G_j\)
    \Comment{\(\mathcal{O}(n)\)}
  \EndFor
  \State Compute \(\im R_Q(\varphi_{i,j})\) using \(w_{i, j}(a)\), \(C_j\)
  \Comment{\(\mathcal{O}(\lvert Q\rvert^{3n^2+2}(\log\lvert Q\rvert)^3)\) by \cref{lem:schreier-sims}}
\EndFor
\State \Return \(s_Q\)
\end{algorithmic}
\end{algorithm}

To compute fundamental groups, it suffices to restrict to the 2-skeleton of the Vietoris--Rips complex for \((V,d)\). 
Let \(r_0 < \cdots < r_m\) denote the distinct filtration values and set \(X_i := \operatorname{VR}_{r_i}(V)\).
Using the spanning tree construction described in \Cref{sec:persistent-fundamental-groups}, we obtain a presentation \(P_i=\langle A_i\mid R_i\rangle\) of \(G_i=\pi_1(X_i)\) with
\[
    |A_i| \leq \binom{n}{2}-(n-1) < \frac{n^2}{2},
    \qquad
    |R_i| \leq \binom{n}{3}.
\]

Computing \(T_i\) by
breadth-first search and \(P_i\) by one pass over the edges and
triangles of \(X_i\) takes \(\mathcal{O}(n^3)\) time.
These guarantees about the size of the presentation \(P_i\) also enter in the following asymptotic bound.

\begin{lemma}\label{lem:orbit-enumeration}
    Let \(Q\) be a finite group given by its multiplication table.
    For each value \(i\), a list of representatives for each \(\operatorname{Aut}(Q)\)-orbit 
    of \(\operatorname{Hom}(G_i,Q)\) can be computed in \(\mathcal{O}(\lvert Q\rvert^{n^2}n^3)\)
    when \(n^2 \geq 2\log_2\lvert Q\rvert + 2\).
\begin{proof}
    Let \(d\) be the number of generators in the presentation \(P_i\) for \(G_i\).
    Any homomorphism \(G_i\to Q\) corresponds to a tuple in \(Q^d\) at which every relator evaluates to the identity.
    The group \(\operatorname{Aut}(Q)\) acts on \(Q^d\) coordinatewise, preserving tuples compatible with \(R_i\).
    To obtain \(\operatorname{Aut}(Q)\), we first compute a generating set for \(Q\) greedily of size \(k\leq\log_2\lvert Q\rvert\).
    Then, we test for each tuple \(h = (h_1,\dots,h_k)\in Q^k\) whether it extends to an automorphism of \(Q\).

    Each test extends \(h\) along the Cayley graph of \(Q\) and checks consistency in \(\mathcal{O}(\lvert Q\rvert k)\),
    so computing \(\operatorname{Aut}(Q)\) takes 
    \(\mathcal{O}(\lvert Q\rvert^{k+1}k) \subseteq \mathcal{O}(\lvert Q\rvert^{\log_2\lvert Q\rvert + 2})\).
    In particular, \(\lvert\operatorname{Aut}(Q)\rvert \leq \lvert Q\rvert^{\log_2\lvert Q\rvert}\).

    We traverse \(Q^d\), marking orbits as they are visited. The first tuple encountered is tested
    against \(R_i\) in \(\mathcal{O}(\lvert R_i\rvert)\) time, and the orbit is marked in 
    \(\mathcal{O}(d\,\lvert\operatorname{Aut}(Q)\rvert)\) time. 
    This yields one representative per orbit in time
    \(\mathcal{O}(\lvert Q\rvert^d(\lvert R_i\rvert + d\,\lvert\operatorname{Aut}(Q)\rvert))\).

    By the preceeding discussion, we have a presentation \(P_i\) for \(G_i\) with at most \(d\leq \frac{n^2}2\) generators
    and at most \(\binom{n}3\) relators of length at most \(3\).
    Hence, the total time is \(\mathcal{O}(\lvert Q \rvert^{n^2 / 2} (n^3 + \frac{n^2}{2} \lvert Q \rvert^{\log_2 \lvert Q \rvert}))\). For \(n^2 \geq 2\log_2\lvert Q\rvert + 2\), this estimate becomes \(\mathcal{O}(\lvert Q\rvert^{n^2}n^3)\).
\end{proof}
\end{lemma}

In practice, we first eliminate by Tietze transformations every generator
that occurs exactly once in a relator, recording its expression in
the remaining generators to rewrite all words \(w_{i,j}\).
The worst-case bound is unaffected by this, since a complex without triangles
admits no elimination.

For pairs \(i \leq j\), each \(a \in A_i\) is represented by
an edge loop in \(X_i \subseteq X_j\) made of two paths in \(T_i\) and one
edge, hence of length at most \(2n-1\). 
Reading of its edges outside \(T_j\) gives a word \(w_{i,j}(a)\)
representing \(\varphi_{i,j}(a)\)~\cite[Prop. 1A.2]{Hatcher},
in \(\mathcal{O}(n^3)\) time for all \(a\in A_i\) in total.

\begin{lemma}\label{lem:schreier-sims}
    Let \(Q\) be a finite group given by its multiplication table.
    The image of \(R_Q(\varphi_{i,j})\), and hence \(s_Q(i,j)\) can be computed in
    \(\mathcal{O}(\lvert Q\rvert^{3n^2+2}(\log\lvert Q\rvert)^3)\) time.
\end{lemma}

\begin{proof}
    Since the quotient map \(G_i \twoheadrightarrow R_Q(G_i)\) is surjective, the image of
    \(R_Q(\varphi_{i,j})\) is equal to the image of the composition \(G_i \twoheadrightarrow R_Q(G_i) \to R_Q(G_j)\). The
    kernel of this last map is the intersection of the kernels of
    \(\psi \circ \varphi_{i,j}\) over \(\psi \in \operatorname{Hom}(G_j,Q)\).
    
    Since \(\ker(\alpha \circ \psi) = \ker \psi\) for
    \(\alpha \in \operatorname{Aut}(Q)\), taking \(\psi \in C_j\) suffices. By the first isomorphism theorem, the image is the subgroup \(H \leq Q^{C_j}\) generated by the
    vectors \((\psi(w_{i,j}(a)))_{\psi \in C_j}\), \(a \in A_i\).

    As \(\lvert C_j\rvert < \lvert Q\rvert^{n^2/2}\), evaluating the
    \(\lvert A_i\rvert < \frac{n^2}2\) words of length at most \(2n-1\) takes
    \(\mathcal{O}(\lvert Q\rvert^{n^2/2}n^3)\).

    Acting regularly on one copy of \(Q\) per factor makes \(H\) a
    permutation group of degree
    \(D = \lvert C_j\rvert\,\lvert Q\rvert < \lvert Q\rvert^{n^2/2+1}\)
    with fewer than \(\frac{n^2}2\) generators and
    \(\log\lvert H\rvert \leq \lvert C_j\rvert \log\lvert Q\rvert\).
    Schreier--Sims computes \(\lvert H\rvert\) in
    \(\mathcal{O}(D^2(\log\lvert H\rvert)^3 + n^2 D^2\log\lvert H\rvert)\)
    \cite[Chapter 4]{intrinsic-seress}, that is, in
    \(\mathcal{O}(\lvert Q\rvert^{3n^2+2}\log(\lvert Q\rvert)^3)\), which
    dominates the evaluation.
\end{proof}

The order of operations matters. For \(Q = C_3\) and the inclusion
\(C_3 \hookrightarrow S_3\), the former is trivial, since every
homomorphism \(S_3 \to C_3\) is trivial, whereas the latter is \(C_3\).

\begin{theorem}\label{thm:q-size-runtime}
    The algorithm \textup{\textsc{PointCloudQSize}} computes the \(Q\)-size invariant of a point cloud 
    \(V\) of finite size \(n = \lvert V\rvert\) in time \(\mathcal{O}(\lvert Q\rvert^{3n^2+2}\,n^4(\log\lvert Q\rvert)^3)\)
    when \(n^2 \geq 2\log_2\lvert Q\rvert + 2\).
\end{theorem}

\begin{proof}
    \(P_i\) presents \(G_i\) and
    the words \(w_{i,j}(a)\) represent \(\varphi_{i,j}(a)\) \cite[Prop. 1A.2 and 1.26]{Hatcher}.
    \Cref{lem:orbit-enumeration} yields the representatives \(C_i\), and
    the proof of \cref{lem:schreier-sims} identifies the image of
    \(R_Q(\varphi_{i,j})\) with the subgroup whose order is computed.

    For the running time, the filtration takes \(\mathcal{O}(n^3)\). Each
    of the \(\mathcal{O}(n^2)\) stages takes \(\mathcal{O}(n^3)\) for
    \(P_i\) and \(\mathcal{O}(\lvert Q\rvert^{n^2}n^3)\) for \(C_i\) by
    \cref{lem:orbit-enumeration}. Each of the \(\mathcal{O}(n^4)\) pairs
    takes \(\mathcal{O}(n^3)\) for the words and
    \(\mathcal{O}(\lvert Q\rvert^{3n^2+2}(\log\lvert Q\rvert)^3)\) for the
    image by \cref{lem:schreier-sims}. In total, this is
    \[
        \mathcal{O}\left(
            n^3
            + n^2\left(n^3 + \lvert Q\rvert^{n^2}n^3\right)
            + n^4\left(n^3 + \lvert Q\rvert^{3n^2+2}(\log\lvert Q\rvert)^3\right)
        \right).
    \]
    The last term dominates, giving
    \(\mathcal{O}(\lvert Q\rvert^{3n^2+2}\,n^4(\log\lvert Q\rvert)^3)\).
\end{proof}

In particular, for a fixed finite target group \(Q\), the worst-case runtime is \(2^{O(n^2)}\) in the number of points. 
In practice, this can be improved from simplifying the group presentations and discarding redundant homomorphisms as discussed above. 

\subsection{Computing the Corank Invariant}

In general, unlike the generating rank, the corank of a finitely presented group is computable. Existing general and theoretical algorithms rely on the theory of equations over free groups \cite[\textsection 9]{Razborov1984}.

In the persistence setting, an additional difficulty arises from the fact that the image of a homomorphism between finitely presented groups does not itself need to be finitely presented. We focus on two cases in which the corank invariant can be computed effectively, which is when the target fundamental group is free or abelian.

\subparagraph{Stallings Foldings for Free Groups.}
When $\pi_1(X_j)$ is free, $\im(\pi_1(X_i) \to \pi_1(X_j))$ is a free subgroup, and so the corank of $\pi_1(X_i) \to \pi_1(X_j)$ is the generating rank of $\im(\pi_1(X_i) \to \pi_1(X_j))$. This rank can be computed using Stallings foldings in \(\mathcal{O}(N \log^* N)\) time, where $N$ is the sum of word lengths of a generating set of $\im(\pi_1(X_i) \to \pi_1(X_j))$ and $\log^*$ is the iterated logarithm \citep{Touikan2006}.

\subparagraph{Abelian Fundamental Groups.}
When $\pi_1(X_j)$ is abelian, $\im(\pi_1(X_i) \to \pi_1(X_j))$ is an abelian subgroup. Considering the decomposition of finitely generated abelian groups and the discussion of \cref{ex:corank-abelian}, the corank of the subgrup $\im(\pi_1(X_i) \to \pi_1(X_j))$ is equal to $1$ if its decomposition contains a copy of $\mathbb{Z}$ and $0$ otherwise.

\medskip

In our experiments further on in \cref{sec:experiments}, we will only compute the corank invariant when we know that the fundamental group is free or abelian at every filtration value.

\section{Examples and Experiments}
\label{sec:experiments}
We now study the information captured by our two rank invariants for persistent fundamental groups and their behavior in computational experiments. We show their complementary distinguishing power beyond first homology with examples of topological spaces with different fundamental groups; how the choice of the target group \(Q\) affects the information captured by the \(Q\)-rank invariant; and the behavior of both invariants on Vietoris--Rips filtrations, in particular, in the context of stability.

\subsection{Distinguishing Power of \texorpdfstring{\(Q\)}{Q}-Rank and Corank}

By construction, $R_Q(G)$ inherits structural features of \(G\) that are preserved under quotients, and properties of \(Q\) that are preserved under finite direct products and subgroups. By \Cref{prop:abelianization-residual}, we require nonabelian target groups to extract information beyond abelianization. We demonstrate the distinguishing power of our invariants through several examples.

\begin{example}[Torus and wedge sum]
The torus \(T^2\) and the wedge sum \(W = S^1\vee S^2\vee S^1\) have identical integral homology groups in all degrees, but their fundamental groups are \(\mathbb{Z}^2\) and \(F_2\), respectively. For \(Q = S_3\), their reductions have orders 36 and 972, respectively, so their \(Q\)-ranks are distinct. Their coranks are also distinct: they are 1 and 2, respectively.
\end{example}

\begin{example}[Knot complements]
All knot complements in \(S^3\) have isomorphic integral homology groups by Alexander duality \citep{Hatcher}, but as in the previous example, their fundamental groups may differ. For the unknot $\pi_1(S^3\setminus K_0)\cong \mathbb{Z}$ is abelian; but for the trefoil knot, $\pi_1(S^3\setminus 3_1)\cong \langle a,b \mid aba=bab\rangle$ is nonabelian and admits a surjective homomorphism onto \(S_3\) given by mapping \(a, b\) to distinct transpositions. 
Its abelianization is \(\mathbb{Z}\) so it also admits a surjection onto \(C_3 \leq S_3\). Its \(S_3\)-reduction is of order at least 18, but the \(S_3\)-reduction of the unknot is of order 6. \(S_3\) therefore distinguishes these knot complements.
\end{example}

\subparagraph{Complementarity.} The \(Q\)-rank and corank capture different aspects of group structure and neither invariant determines the other. For instance, the Klein bottle and \(\mathbb{RP}^2\vee S^1\) have identical homology and equal corank, but different \(S_3\) ranks. On the other hand, the following example shows that even a finite collection of \(Q\)-rank invariants cannot determine the corank.

\begin{example}[Corank beyond finite quotients]
Let \(Q_1, \ldots, Q_k\) be nontrivial finite groups and let \(m\) be the lcm of their exponents. Take the groups \(G = F_2 = \langle a,b \rangle; H = \langle a,b \mid [a,b]^m = 1 \rangle\). Every homomorphism from \(G\) to any \(Q_i\) factors through \(H\), so \(R_{Q_i}(G) \cong R_{Q_i}(H)\ \forall\ i\). Both groups have abelianization \(\mathbb{Z}^2\), but \(\operatorname{corank}(G)=2\) while \(\operatorname{corank}(H)=1\): Since free groups are torsion-free, the images of \(a\) and \(b\) under any homomorphism from \(H\) to a free group must commute and therefore generate a cyclic subgroup. So, the corank distinguishes groups that cannot be distinguished by any of the chosen \(Q\)-ranks. 

\Cref{tab:pairs} gives examples distinguished by the \(S_3\) rank, corank, or both. Here, \(X_3\) denotes the CW complex obtained by attaching a 2-cell to \(S^1\vee S^1\) along the word \([a,b]^3\); the \(S^3\) sizes were computed using the algorithms from \Cref{sec:algorithms}.
\end{example}

\begin{table}[t]
    \centering
    \caption{Pairs of spaces that can be distinguished by \(S_3\)-size (and so \(S_3\)-rank), corank, or both. The last space \(U\) is obtained by gluing a circle onto $S^1 \vee S^1$ via the path $[a, b]^3$, where $a$ and $b$ are the generators of $\pi_1(S^1 \vee S^1)$ and $[a, b] = aba^{-1}b^{-1}$ is the commutator.}
    \label{tab:pairs}\begin{tabular}{lrrrr}
        \toprule
        Space & $\pi_1$ & $H_1$ & $s_{S_3}$ & corank \\
        \midrule
        $T^2$ & $\mathbb{Z}^2$ & $\mathbb{Z}^2$ & $36$ & $1$ \\
        $S^1 \vee S^2 \vee S^1$ & $F_2$ & $\mathbb{Z}^2$ & $972$ & $2$ \\
        \midrule
        Klein bottle & $\mathbb{Z} \rtimes \mathbb{Z}$ & $\mathbb{Z} \oplus C_2$ & $36$ & $1$ \\
        $\mathbb{RP}^2 \vee S^1$ & $\mathbb{Z} * C_2$ & $\mathbb{Z} \oplus C_2$ & $108$ & $1$ \\
        \midrule
        $S^1 \vee S^1$ & $F_2$ & $\mathbb{Z}^2$ & \(972\) & $2$ \\
        $U$ & $\langle a, b \mid [a, b]^3 \rangle$ & $\mathbb{Z}^2$ & $972$ & $1$ \\
        \bottomrule
    \end{tabular}
\end{table}

\subparagraph{Choice of Target Group.} The distinguishing power of the \(Q\)-rank depends on the structure of \(Q\), not only its order. For the Klein bottle and \(\mathbb{RP}^2\vee S^1\), the target \(D_4\) gives reduction orders \((16, 16)\) whereas \(D_8\) gives \((16, 128)\). Similarly, for the target \(A_4\) gives \((12, 12)\) while \(A_5\) gives \((900, 60)\). Larger target groups do not necessarily give larger reductions: For \(\mathbb{RP}^2\vee S^1\), the targets \(Q_8, \mathrm{Dic}_3, Q_{16}\) give reduction orders 8, 24, 16, respectively, although they have increasing order. Here, we used the convention that \(|D_n|=2n\).

\subsection{Experiments on Filtered Data}

\begin{figure}[tbp]
\centering
\resizebox{.8\linewidth}{!}{\input{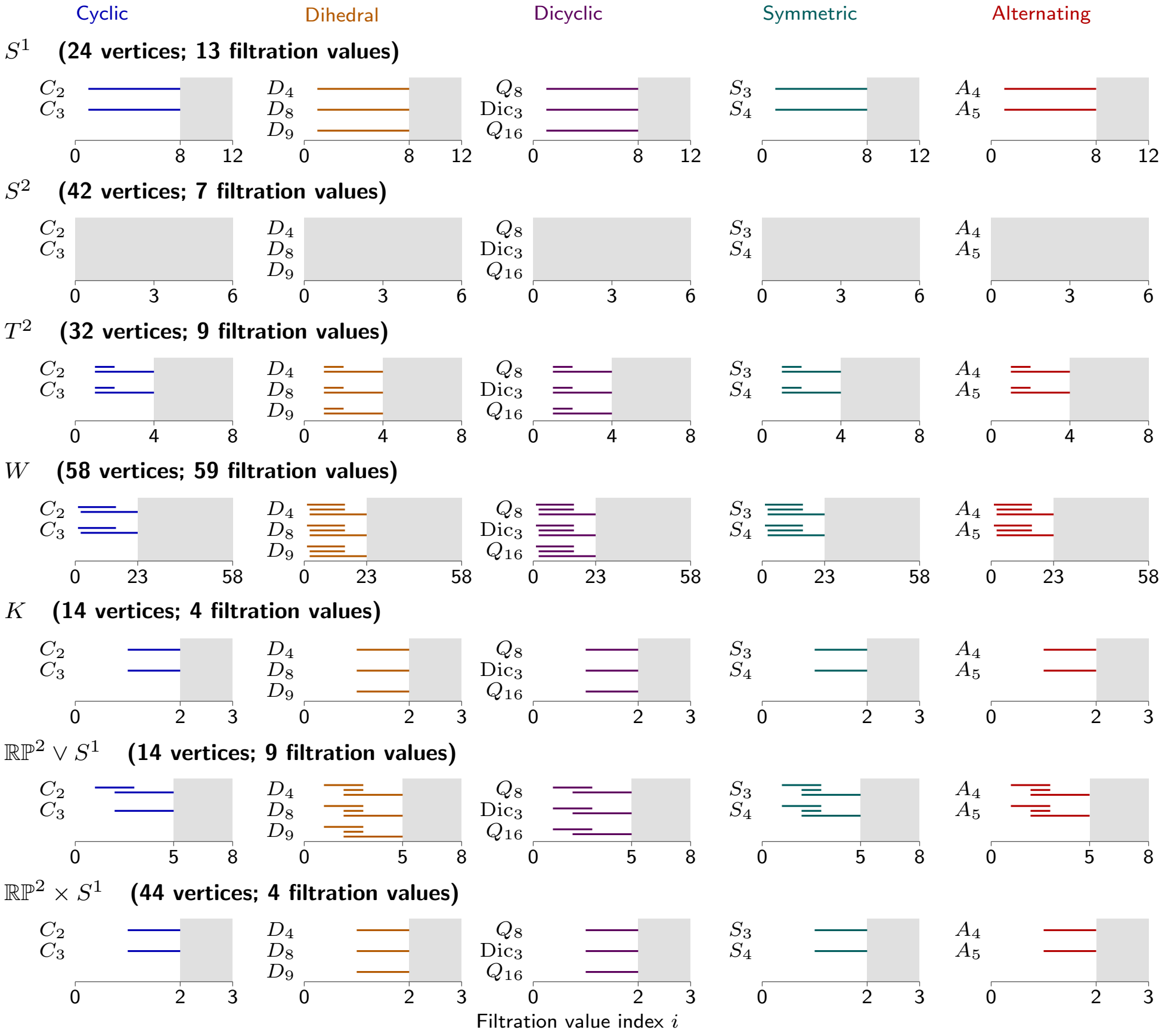}}
\caption{Weighted barcodes for $Q$-rank. The grayed-out regions are where the fundamental group is trivial.}
\label{fig:q-rank}
\end{figure}

We implemented the algorithms of \cref{sec:algorithms} and computed \(Q\)-rank and corank invariants for several toy topological spaces and finite groups \(Q\). Specifically, we consider triangulations of the following spaces: the circle $S^1$, the sphere $S^2$, the torus $T^2$, the wedge sum of two circles and a sphere $W = S^1 \vee S^2 \vee S^1$, the Klein bottle $K$, the wedge sum $\mathbb{RP}^2 \vee S^1$, and the product $\mathbb{RP}^2 \times S^1$. For \(Q\), we consider the cyclic groups \(C_2\) and \(C_3\), the dihedral groups \(D_4\), \(D_8\), and \(D_9\), the dicyclic groups \(Q_8\), \(\operatorname{Dic}_3\), and \(Q_{16}\), the symmetric groups \(S_3\) and \(S_4\), and the alternating groups \(A_4\) and \(A_5\). We also consider perturbations of the first four spaces. We follow \cref{def:weighted-barcode} and apply the Möbius inversion on our rank invariants. \cref{fig:q-rank} summarizes the weighted barcodes of the \(Q\)-rank invariants.

\begin{figure}[tbp]
\centering
\includegraphics[width=.7\linewidth]{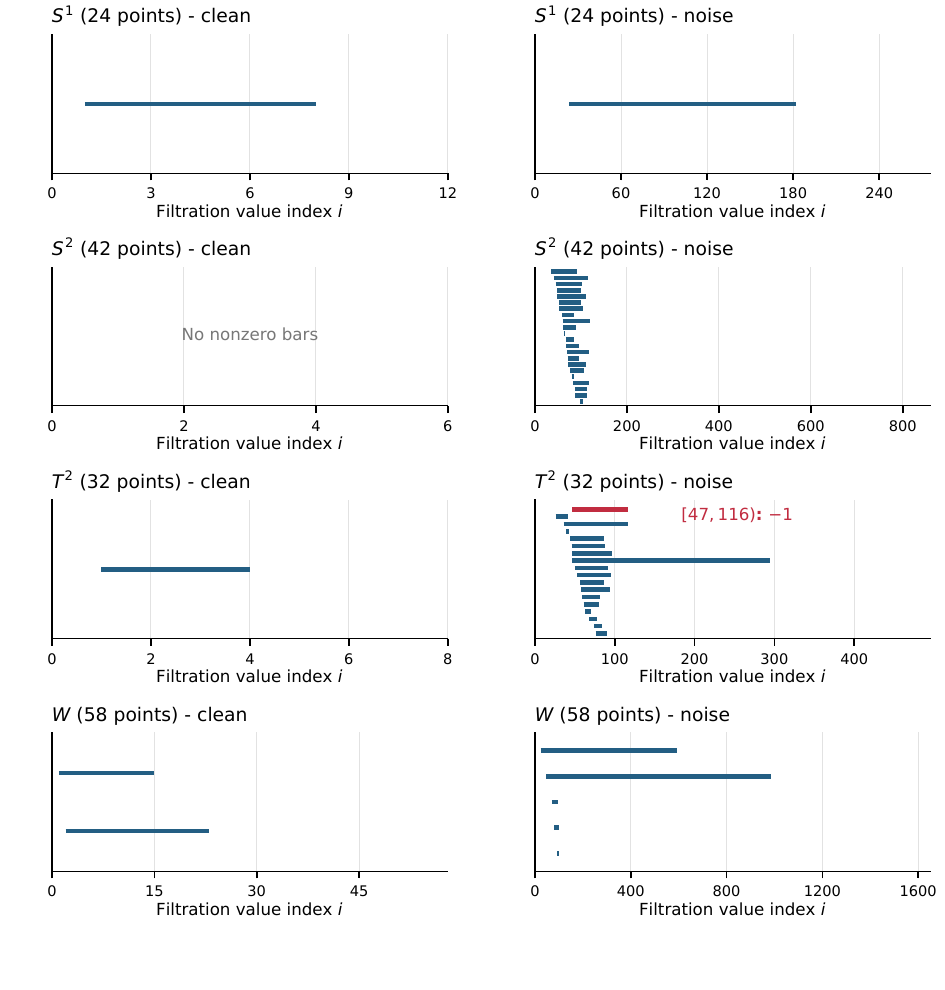}
\caption{Clean (left) and noisy (right) signed corank diagrams for the four original models. Blue indicates positive coefficients and red negative coefficients.}
\label{fig:signed-corank}
\end{figure}

\cref{fig:signed-corank} summarizes the barcodes obtained by applying the Möbius transformation to the corank invariant on clean and noisy version of the first four datasets. We observe one occurrence of a bar with negative multiplicity, which is due to the four-point inequality not holding for the corank invariant (\cref{prop:corank_properties}).

In addition to these experiments, we empirically check the equality between the erosion and weighted bottleneck distances. Full details of all experiments and implementations are given in Appendix \cref{app:ys-experiments}, along with additional experimental results.

\subparagraph{Software Availability and Reproducibility.} The code repository is available at:
\begin{center}
\url{https://github.com/Yulin-Song/persistent-group-invariants-artifact/}
\end{center}

\section{Discussion}
\label{sec:discussion}
We introduced two complementary notions of rank
for persistent homotopy: the \(Q\)-rank and the
corank. The former generalizes the classical
rank invariant over prime fields and admits a
stable weighted barcode representation, while
the latter captures information about free
quotients. We developed computational approaches
for both invariants and studied their
distinguishing power beyond persistent homology. Our constructions connect persistence theory with geometric group theory, creating new directions for studying nonabelian topological invariants.

Future directions include the principled selection
of target groups \(Q\) to balance distinguishing
power and computational efficiency, the study of
alternative rank notions such as generating rank,
and the development of stability guarantees for
invariants derived from free quotients. 

\section*{Acknowledgments}
We wish to thank Jacob Bamberger and Vin de Silva for helpful conversations and suggestions.

K.\nobreak\,F.\ and A.\nobreak\,M.\ are supported by the EPSRC AI Hub on Mathematical Foundations of Intelligence: An ``Erlangen Programme'' for AI No. EP/Y028872/1. Y.\nobreak\,S.\ is supposed by a China Scholarship Council (CSC) Imperial Scholarship. I.\nobreak\,R.\ is supported by the Wallenberg Foundation and WASP Postdoctoral Scholarship (KAW 2025.0431).

\section*{AI Usage Disclosure}

In addition to routine usage, generative AI was used for assistance with writing and debugging code, in particular in implementing the computation of the \(Q\)-rank and corank invariants, as well as suggesting examples and experiments. All AI outputs were generated under careful human guidance, reviewed and verified by the authors, who take full responsibility for the final content.


\clearpage

\bibliographystyle{plainnat}
\bibliography{refs}

\clearpage
\appendix

\section{Experiments on Filtered Data}
\label{app:ys-experiments}
We evaluate our invariants on Vietoris--Rips filtrations on 7 datasets using 12 target groups. All 48 comparisons between clean and perturbed datasets satisfy the stability bound in \Cref{cor:qrank-weighted-gh}. Equality between the erosion and weighted bottleneck distances is observed empirically in all cases. Moreover, the Möbius inversion of the persistent corank for the noisy torus gives a negative coefficient of \(-1\), which gives an emprical demonstration of the failure of the four-point inequality.

\begin{figure}[tbp]
\centering
\includegraphics[width=.80\linewidth,height=.60\textheight,keepaspectratio]{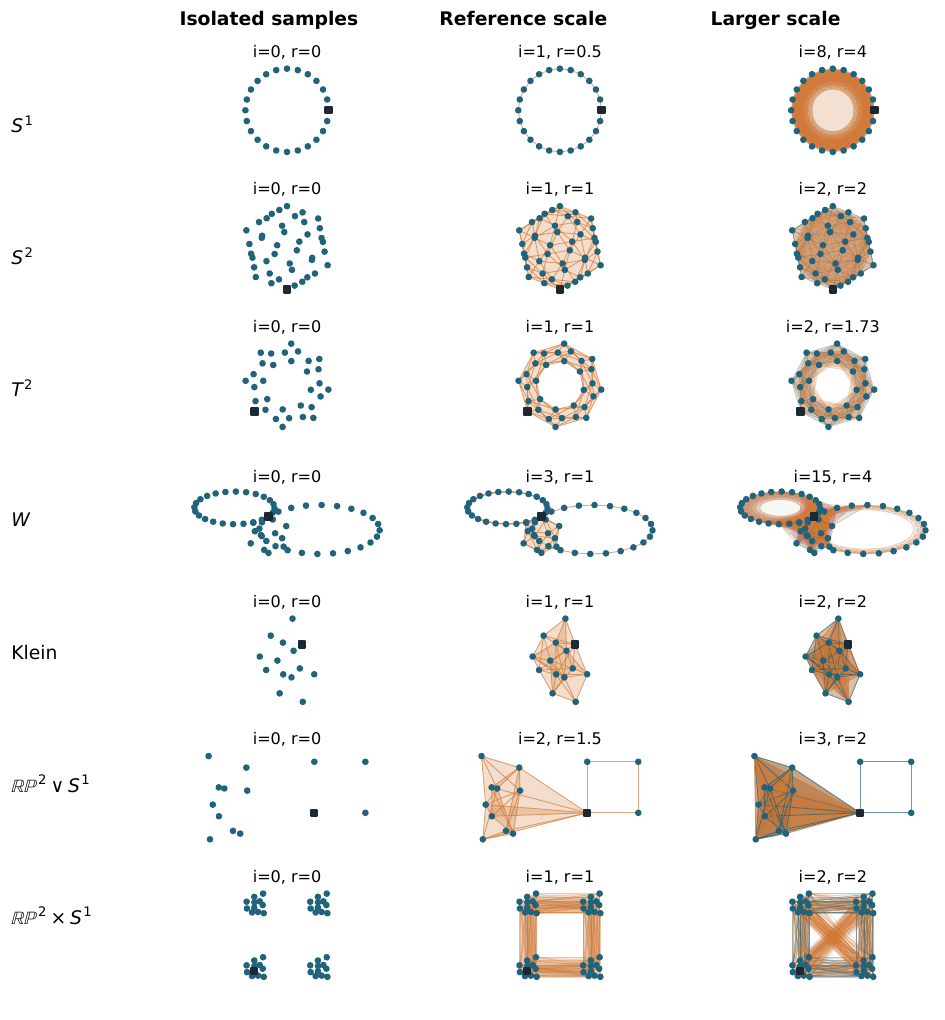}
\caption{Clean filtrations of the seven inputs. Each row shows three actual thresholds, with the stage index and scale labelled. Shading indicates triangles. The displayed positions are for visualisation; distances are the metrics described above.}
\label{fig:ys-clean-filtrations}
\end{figure}

\subparagraph{Description of Datasets.}
The filtrations use every distinct pairwise distance, including zero, with a fixed basepoint.
The circle is a 24-cycle of circumference $12$, with edge lengths $1/2$.
The sphere is a subdivided icosahedral mesh with $42$ vertices and unit edge weights.
Both use graph shortest-path distances.
The flat torus uses $32$ points of a $4\times8$ triangular lattice with periodic Euclidean quotient distance.
For $W$, two 24-cycles and a 12-vertex sphere are joined at the basepoint; their edge weights are $1/2,3/4,1$, respectively.
Distances between pieces add through the common point.
The remaining three inputs use graph distances on flag triangulations; the attached circle in $\mathbb{RP}^2\vee S^1$ has edge weights $3/2$, and all other edges have weight $1$.
Figure~\ref{fig:ys-clean-filtrations} shows the resulting Rips complexes.

\begin{figure}[tpb]
\centering
\includegraphics[width=.80\linewidth,height=.60\textheight,keepaspectratio]{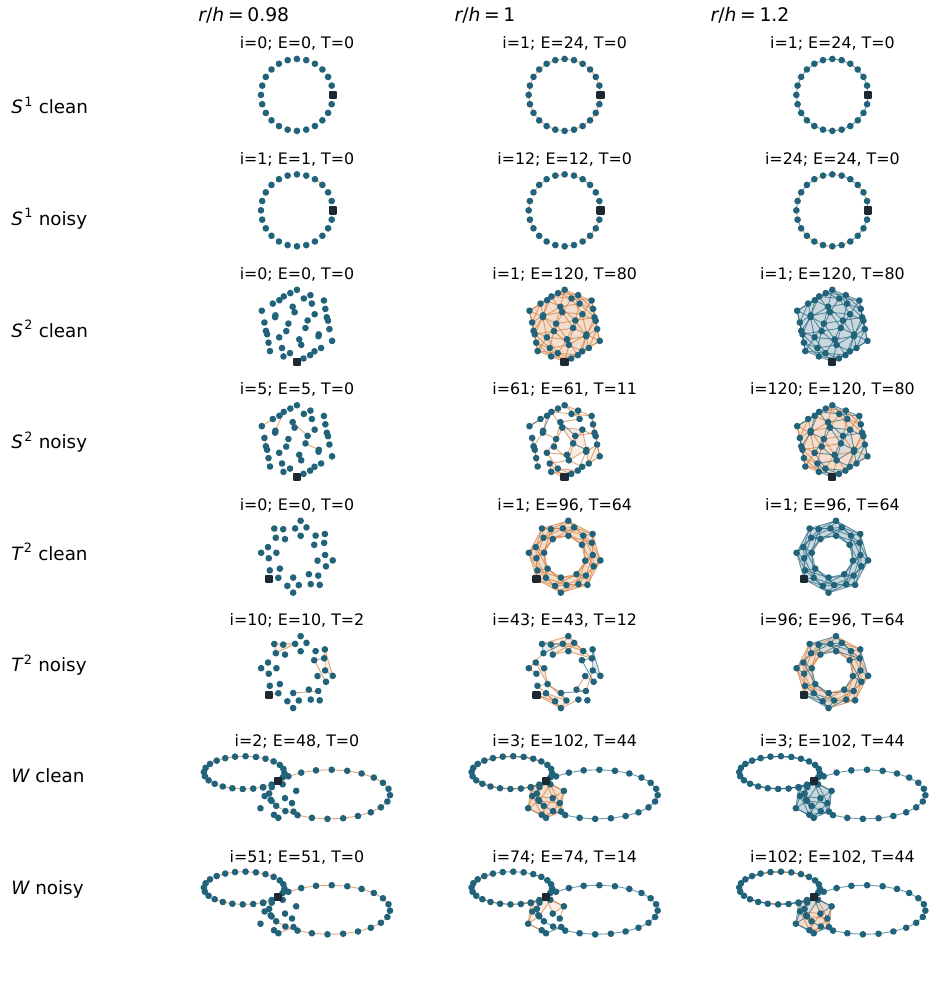}
\caption{Clean and noisy filtrations of $S^1,S^2,T^2,W$ at matched scales. Paired rows use the same display positions; edges and triangles follow their respective metrics. The columns use $r/h=0.98,1,1.2$; for display, $h=0.5,1,1,1$, respectively, with the sphere-piece value used for $W$. The perturbation formula still uses each piece's own $h$.}
\label{fig:ys-noisy-filtrations}
\end{figure}

\subparagraph{Noise and Stability Measurements.}
We use the four original models and six probes $C_2,C_3,S_3,D_4,Q_8,A_5$ for the stability checks.
For each piece, perturb the sampled positions by
\[
 p'_v=p_v+\eta h z_v,\qquad z_v\sim N(0,I),\qquad p'_0=p_0,
\]
where $h$ is its original mesh-edge length and the common basepoint is fixed: see \cref{fig:ys-noisy-filtrations} for a visualization of the perturbed datasets.
The circle, sphere and $W$ retain their mesh graphs; edge weights are multiplied by the ratio of perturbed to original Euclidean edge lengths, then shortest paths are recomputed.
For the torus, quotient distances are recomputed using the same period lattice.
All noise plots use $\eta=0.01$; the distance checks also include $\eta=0.03$.

Let $\delta=\max_{u,v}|d_{\mathrm{clean}}(u,v)-d_{\mathrm{noisy}}(u,v)|$.
Table~\ref{tab:ys-stability-checks} gives the exact distance calculations at $\eta=0.01$.
All $48$ comparisons satisfy the same-vertex bound of \Cref{cor:qrank-weighted-gh}. Weighted bottleneck distances use the splittable-mass matching of \Cref{def:qrank-weighted-bottleneck}; the equality $d_E=d_B^{\mathrm{wt}}$ was observed in these samples and is not asserted in general.
Both distances were minimised in physical scale. No optimal Gromov--Hausdorff or group-interleaving distance is claimed.

\begin{table}[H]
\centering
\caption{Weighted stability checks for $\eta=0.01$, seed $101$. Ungrouped rows agree for all six probes. Here $d_E$ compares $r_Q^X,r_Q^Y$ and $d_B^{\mathrm{wt}}$ compares the weighted barcodes $\mu_Q^X,\mu_Q^Y$.}
\label{tab:ys-stability-checks}
\begin{tabular}{lrr}
\hline
Space and probes & $d_E=d_B^{\mathrm{wt}}$ (observed) & $\delta$\\
\hline
$S^1$ & 0.017661568784 & 0.025342915225\\
$S^2$ & 0.017977869023 & 0.071729966032\\
$T^2$: $C_2,C_3$ & 0.014181250815 & 0.041546787714\\
$T^2$: $S_3,A_5,Q_8,D_4$ & 0.016323582295 & 0.041546787714\\
$W$ & 0.023389623636 & 0.061028039026\\
\hline
\end{tabular}
\end{table}

\begin{figure}[tpb]
\centering
\includegraphics[width=\linewidth,height=.6\textheight,keepaspectratio]{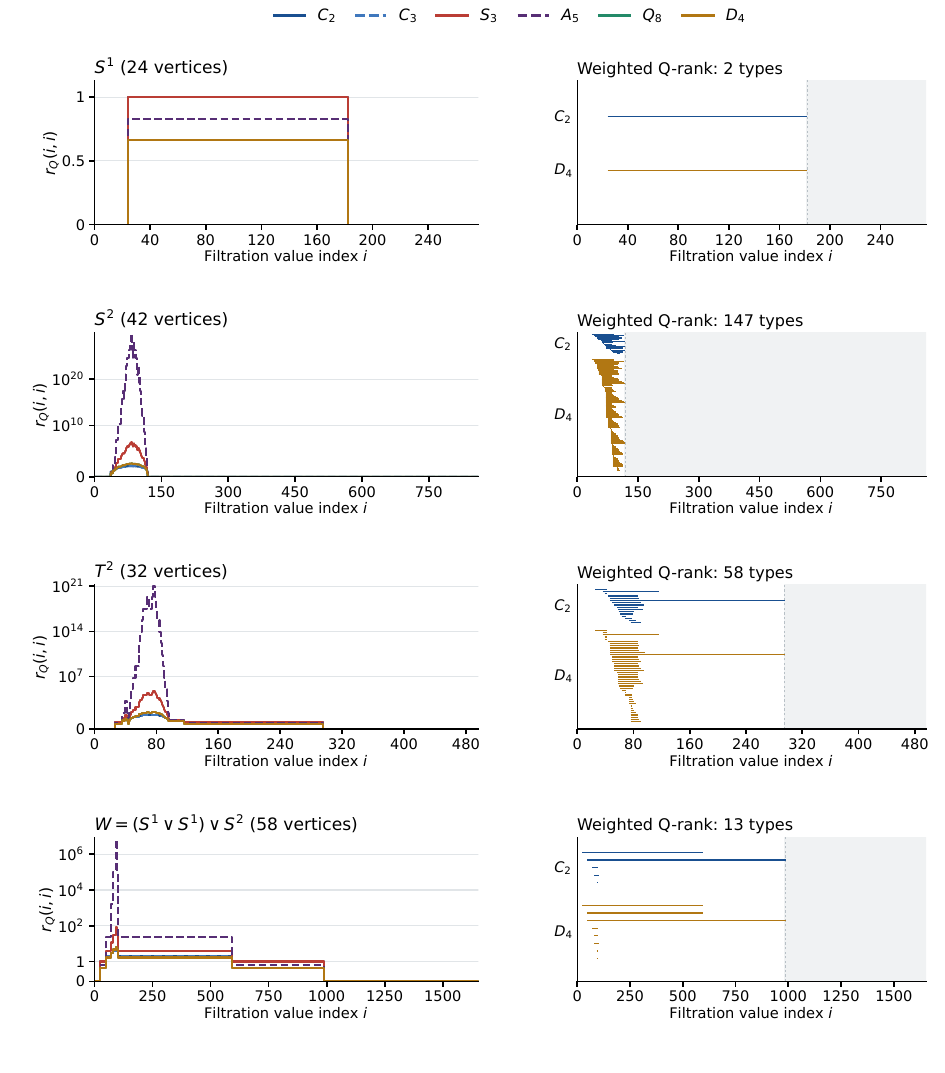}
\caption{Noisy diagonal $Q$-rank curves for six probes (left, symlog scale) and weighted $r_Q$ diagrams for $C_2,D_4$ (right). Each line denotes a nonzero interval type. Grey tails certify trivial fundamental groups; exact weights remain in the experimental data.}
\label{fig:ys-noisy-qrank}
\end{figure}

\subparagraph{Effect of Noise on \texorpdfstring{$Q$}{Q}-Rank.}
Figure~\ref{fig:ys-noisy-qrank} shows the additional short intervals created by noise.
Their appearance is compatible with stability, which permits small shifts of the physical scale; a number of stages is not a physical interval length.

\subparagraph{Runtimes.}
Table~\ref{tab:ys-runtime} reports wall times from single runs on AMD EPYC 7742 processors, using one CPU core and 4\,GB RAM per job. We used Linux 4.18.0, Python 3.12.3 and SymPy 1.14.0; numerical-library threads were limited to one and no GPU was used.

Starting from a stored finite metric, times include the Rips construction, fundamental-group presentations, induced maps and invariant values for all $i\le j$.
Each $Q$-size entry gives the total time for all tested $Q$: $17$ for clean inputs ($12$ displayed above), $6$ for noisy inputs. Filtration, presentations and maps are shared across $Q$.\par Edge-path contracts a spanning tree in the basepoint component; non-tree edges give generators and triangles give relations. Morse-reduced additionally applies an acyclic discrete Morse matching and transports the induced maps. Both use algebraic simplification. Each column times its full invariant computation, including presentation and map construction.\par The dimensionless noise amplitude $\eta$ gives coordinate-wise Gaussian standard deviation $\eta h$, where $h$ is the original mesh-edge length of each sampled piece; $\eta=0$ denotes clean data.

\begin{table}[tb]
\centering\small
\setlength{\tabcolsep}{4pt}
\caption{Full computation times (seconds) for the four named invariant pipelines. $n=|V|$; $m+1$ counts filtration values, including zero. Dashes mark corank calculations that were not run.}
\label{tab:ys-runtime}
\begin{tabular}{lrrrrrrr}
\toprule
 & & & & \multicolumn{2}{c}{$Q$-size (all $Q$)} & \multicolumn{2}{c}{Corank}\\
\cmidrule(lr){5-6}\cmidrule(lr){7-8}
Input & $\eta$ & $n$ & $m+1$ & \shortstack{Edge-path\\$Q$-size} & \shortstack{Morse-reduced\\$Q$-size} & \shortstack{Edge-path\\corank} & \shortstack{Morse-reduced\\corank}\\
\midrule
\multicolumn{8}{l}{Clean inputs}\\
$S^1$ & 0 & 24 & 13 & 1.99 & 2.04 & 9.76 & 7.17\\
$S^2$ & 0 & 42 & 7 & 2.29 & 2.01 & 6.06 & 6.86\\
$T^2$ & 0 & 32 & 9 & 2.28 & 2.60 & 5.73 & 13.14\\
$W$ & 0 & 58 & 59 & 7.54 & 8.11 & 13.95 & 11.69\\
$K$ & 0 & 14 & 4 & 2.06 & 2.02 & --- & ---\\
$\mathbb{RP}^2\vee S^1$ & 0 & 14 & 9 & 2.17 & 2.02 & --- & ---\\
$\mathbb{RP}^2\times S^1$ & 0 & 44 & 4 & 2.59 & 2.55 & --- & ---\\
\midrule
\multicolumn{8}{l}{Noisy inputs}\\
$S^1$ & 0.01 & 24 & 277 & 1.63 & 1.79 & 4.00 & 9.39\\
$S^1$ & 0.03 & 24 & 277 & 1.86 & 1.36 & 7.49 & 8.72\\
$S^2$ & 0.01 & 42 & 862 & 2.37 & 3.28 & 5.91 & 7.23\\
$S^2$ & 0.03 & 42 & 862 & 2.44 & 2.93 & 3.79 & 4.31\\
$T^2$ & 0.01 & 32 & 497 & 24.04 & 9.50 & 10.80 & 6.67\\
$T^2$ & 0.03 & 32 & 497 & 5.13 & 4.03 & 21.38 & 20.87\\
$W$ & 0.01 & 58 & 1654 & 40.69 & 42.72 & 54.99 & 58.90\\
$W$ & 0.03 & 58 & 1654 & 43.15 & 43.89 & 61.66 & 59.43\\
\bottomrule
\end{tabular}
\end{table}

Times exclude interpreter startup, final output writing, input and noise generation, queuing, independent validation, homology and topology baselines, logarithmic normalization, interval-diagram postprocessing and stability-distance calculations.


\end{document}